\documentclass[11pt,reqno]{amsart}
\usepackage[margin=3cm]{geometry}
\usepackage[T1]{fontenc}
\usepackage{lmodern}
\usepackage{mathrsfs,amssymb,mathtools}
\usepackage[expansion=false]{microtype}
\usepackage{xcolor}
\usepackage{hyperref}
\definecolor{refblue}{RGB}{0,89,255}
\definecolor{citegreen}{RGB}{0,180,0}
\hypersetup{
 colorlinks=true,
 linkcolor=refblue,
 citecolor=citegreen,
 urlcolor=black,
 pdftitle={Complements on log surfaces and threefolds}
}
\numberwithin{equation}{subsection}
\theoremstyle{plain}
\newtheorem{theorem}[subsection]{Theorem}
\newtheorem{lemma}[subsection]{Lemma}
\newtheorem{proposition}[subsection]{Proposition}
\newtheorem{corollary}[subsection]{Corollary}
\theoremstyle{definition}
\newtheorem{definition}[subsection]{Definition}
\newtheorem{example}[subsection]{Example}

\newcommand{\CC}{\mathbb C}
\newcommand{\ZZ}{\mathbb Z}
\newcommand{\PP}{\mathbb P}
\newcommand{\QQ}{\mathbb Q}
\newcommand{\FF}{\mathbb F}
\newcommand{\RR}{\mathbb R}
\newcommand{\OOO}{\mathscr O}
\newcommand{\qq}{\mathbin{\sim_{\scriptscriptstyle\QQ}}}
\newcommand{\eps}{\varepsilon}
\newcommand{\divi}{\operatorname{div}}
\newcommand{\ord}{\operatorname{ord}}
\newcommand{\Fix}{\operatorname{Fix}}
\newcommand{\rk}{\operatorname{rk}}
\newcommand{\NS}{\operatorname{NS}}
\newcommand{\Cl}{\operatorname{Cl}}
\newcommand{\Compl}{\operatorname{Compl}}
\newcommand{\arx}[1]{\href{https://arxiv.org/abs/#1}{\mbox{arXiv:#1}}}
\newcommand{\doi}[1]{\href{https://doi.org/#1}{\mbox{doi:#1}}}

\title{Complements on log surfaces and threefolds}
\author{Konstantin Loginov}
\address{Steklov Mathematical Institute of Russian Academy of Sciences, 8 Gubkina Street, Moscow 119991, Russia}
\email{loginov@mi-ras.ru}
\begin{document}
\begin{abstract}
We prove that the possible minimal complement indices of projective
$\RR$-complementary log canonical surface pairs with standard
coefficients are the positive integers $n$ with $\varphi(n)\leqslant20$
and $n\ne60$, where $\varphi$ is Euler's totient function. We
characterize the surface pairs of minimal complement index $66$ and prove
that they form finitely many isomorphism classes. The same numerical
restrictions hold for the least index of a non-klt complement of a
klt threefold germ with standard coefficients. We classify the
germs attaining index $66$ and prove that $66$ is also the sharp
bound for the least non-klt complement index on non-exceptional
Fano type threefolds with zero boundary.
\end{abstract}

\maketitle
\tableofcontents

\section{Introduction}

We work over the field of complex numbers $\CC$. 
We study the least indices of complements on surfaces and of non-klt
complements on threefolds. 
For $\mathbb F=\QQ$ or $\RR$, an $\mathbb F$-complement of a pair
$(X,B)$ is a boundary $\Theta\geqslant B$ with coefficients in
$\mathbb F$ such that $(X,\Theta)$ is log canonical and
$K_X+\Theta\sim_{\mathbb F}0$.
For standard coefficients of $B$, an $n$-complement is such a boundary
with $n(K_X+\Theta)\sim0$. For a projective pair, we write $\Compl(X,B)$
for the least such $n$. See Section~\ref{reduction} for the general
definitions. 
A projective pair $(X,B)$ admitting a $\QQ$-complement is
\emph{exceptional} if every $\QQ$-complement $\Theta$ gives a klt
pair $(X,\Theta)$, and \emph{non-exceptional} if it admits a non-klt
$\QQ$-complement. 

Shokurov proved boundedness of complements for log surfaces with
standard coefficients and nef and big log anticanonical divisor
\cite[Main Theorem~1.4]{Sho}. In the non-exceptional case his argument
gives a regular complement of index $1$, $2$, $3$, $4$, or $6$
\cite[Remark~1.14 and Inductive Theorem~2.3]{Sho}.  
Kudryavtsev conjectured that the minimal complement index
$\Compl(S,B)$ is at most $66$ for projective $\QQ$-complementary
surface pairs $(S,B)$ with standard coefficients and nef log
anticanonical divisor \cite[Remark~2.5]{K}.
In this setting, he proved the bound for exceptional pairs having
a prime divisor over $S$ of log discrepancy at most $1/7$
\cite[Corollary~2.4]{K}. Birkar and Liu proved the bound
$\Compl(S,B)<2\cdot42!\cdot84^{128\cdot42^5}$ for projective
$\RR$-complementary surface pairs $(S,B)$ with standard coefficients
\cite[Theorem~5.9]{BL}.
Our main result is as follows. 

\begin{theorem}\label{main}
Let $(S,B)$ be a projective log canonical surface pair with standard
coefficients admitting an $\RR$-complement. Then $n=\Compl(S,B)$
satisfies
$
 \varphi(n)\leqslant 20$ and $n\ne60.
$
Here $\varphi$ is Euler's totient function. Conversely, every such $n$
occurs as the minimal index of a complement of a projective klt surface
pair with standard coefficients and $K_S+B\qq 0$.
\end{theorem}

Shokurov discussed complements arising from quotients of K3 surfaces
in \cite[Example--Problem~1.12]{Sho}.
A finite order automorphism of a K3 surface is \emph{purely non-symplectic}
if the group it generates acts faithfully on the space of holomorphic
two-forms. The maximum order of a purely non-symplectic automorphism
of a complex K3 surface is $66$ \cite[Introduction]{Keum}.
For pairs $(\PP^2,B)$ with $-(K_{\PP^2}+B)$ ample and $B$ supported on
lines in general position with standard coefficients, Prokhorov found
that the maximum of the minimal complement indices is $66$
\cite[Example~10.3.1]{Pro}.
For projective klt log Calabi--Yau surface pairs with standard
coefficients, Ishii obtained the upper bound $66$ for its 
index \cite[Remark~2.14]{Ish}. Masamura determined the full set of
global indices of these pairs \cite[Proposition~3.2]{Mas}.

The two largest numbers in Theorem~\ref{main} are $66$ and $54$.
The pairs of minimal complement index $66$ in
Examples~\ref{plane} and~\ref{ruled} lie on $\PP^2$ and $\FF_1$,
respectively, and have nef and numerically nontrivial log
anticanonical divisor. In particular, $N(2,1)=N_{\rm ft}(2,1)=66$
in the notation of
\cite[Definitions~3.1 and~3.2]{BL}.

Up to isomorphism, there are two klt log Calabi--Yau surface pairs
with standard coefficients and index $66$ \cite[Proposition~3.5]{ETW}.
Example~\ref{weightedplane} gives the pair $(S_0,B_0)$ on
$S_0=\PP(12,11,1)$. In Example~\ref{resolvedquotient}, $S_1$ is the
quotient of the minimal resolution of the index one cover of
$(S_0,B_0)$ by the $\boldsymbol\mu_{66}$-action, and $B_1$ is
the boundary induced by ramification of the quotient map.

\begin{theorem}\label{extremal}
Let $(S,B)$ be a projective log canonical surface pair with standard
coefficients admitting an $\RR$-complement. Then $\Compl(S,B)=66$
if and only if there is a birational morphism $g\colon S\to S_0$
such that, for $B_0=g_*B$ and $K_{S_0}=g_*K_S$, we have
\[
 K_S+B\leqslant g^*(K_{S_0}+B_0)
\]
and $(S_0,B_0)$ is one of the pairs in
Examples~\ref{plane}--\ref{weightedplane}.
There are finitely many isomorphism classes of such pairs $(S,B)$
with $\Compl(S,B)=66$.
\end{theorem}

By Proposition~\ref{forced}, if $\Compl(S,B)=66$, then $B$ has
components with coefficients $1/2$, $2/3$ and $10/11$. 
For $-(K_S+B)$ nef and numerically nontrivial,
Theorem~\ref{nef} classifies the pairs of minimal complement index $66$
up to isomorphism. For every pair with $\Compl(S,B)=66$,
Corollary~\ref{allindices66} gives uniqueness of the $66$-complement
and determines all complement indices.

We call a projective klt surface pair $(S,B)$ a klt log del Pezzo pair
if $-(K_S+B)$ is ample. We write $\alpha(S,B)$ for its alpha invariant
and $\delta(S,B)$ for its stability threshold
(see Definition~\ref{stabilityinvariants}).

\begin{corollary}\label{alphasection}
Let $(S,B)$ be a klt log del Pezzo pair with standard coefficients.
Then
$
 \alpha(S,B)\leqslant66$ and $\delta(S,B)\leqslant198.
$
The pair in Example~\ref{plane} attains both bounds. \end{corollary}

We now turn to threefold singularities. For a klt germ $(X,B;x)$
we denote by $\Compl'(X,B;x)$ the least $n>0$ for which there is
an $n$-complement $\Theta$ near $x$ such that $(X,\Theta)$ is not
klt at $x$. We write $\Compl(X,B;x)$ if we allow klt complements.
For $B=0$ we omit $B$ from the notation. For a terminal threefold
germ, the Du Val anticanonical section in the Reid--Mori theory
gives a plt $1$-complement, so $\Compl'(X;x)=1$
\cite[Example~4.1.9(ii)]{Pro} \cite[Theorem~B.8]{HLL}.
Ishii and Prokhorov conjectured that $\Compl'(X;x)\leqslant66$
for canonical threefold singularities \cite[p.~16]{IP}.
They pointed out that equality holds for the Brieskorn singularity
of type $(2,3,11,13)$.

A klt germ $(X,B;x)$ admitting a $\QQ$-complement is
\emph{exceptional} if for every $\QQ$-complement $\Theta$ near $x$,
at most one prime divisor over $X$ with center containing $x$ has log
discrepancy zero with respect to $(X,\Theta)$ \cite[Definition~2.2]{PS}.
Moraga expected the bound $\Compl'(X,B;x)\leqslant66$ for
exceptional three-dimensional klt germs with standard coefficients
\cite[Section~3.6, after Theorem~3.21]{Mor}.
We apply Theorem~\ref{main} to threefold germs using the local
complement theory of Prokhorov and Shokurov \cite{PS}.

\begin{theorem}\label{localbound}
Let $(X,B;x)$ be a three-dimensional klt germ with standard
coefficients. Then $n=\Compl'(X,B;x)$ satisfies
$
 \varphi(n)\leqslant20$ and $n\ne60.
$
In particular, $n\leqslant66$.
\end{theorem}

For a finite quotient $\pi\colon V\to X$, the induced
boundary on $X$ is $B_\pi=\sum_P(1-1/e_P)P$, where $P$ runs through
the prime divisors on $X$ and $e_P$ is the common ramification index
of the prime divisors above $P$.

\begin{theorem}\label{localclassification}
Let $(X,B;x)$ be a three-dimensional klt germ with standard
coefficients and let $r$ be the Cartier index of $K_X+B$ at $x$.
Then $\Compl'(X,B;x)=66$ if and only if $(X,B;x)$ is analytically
isomorphic to $(V/\boldsymbol\mu_r,B_\pi;\pi(0))$, where $\pi$ is
the quotient map for the following action on $(V,0)$.
\begin{enumerate}
\item We have
\[
 (V,0)=\bigl(\{u^2+v^3+w^{11}+t^{13}+h=0\},0\bigr)
 \subset(\CC^4,0),
\]
where $h$ is a convergent power series.
\item The group $\boldsymbol\mu_r$ of $r$th roots of unity acts
diagonally on $\CC^4$ with weight vector $(429,286,78,66)$ in the
coordinates $u,v,w,t$.
\item Each monomial of $h$ has weighted degree greater than $858$
and congruent to $858$ modulo~$r$.
\end{enumerate}
If $\Compl'(X,B;x)=66$, put $q=\gcd(r,858)$. Then
\[
 \Cl(X,x)=\langle q(K_X+B)\rangle\simeq\ZZ/(r/q)\ZZ,\qquad
 \operatorname{mld}_x(X,B)=\frac1r,\qquad
 \Compl(X,B;x)=\min\{r,66\}.
\]
Moreover, $B=0$ if and only if $q=1$.
\end{theorem}

In particular, a canonical threefold singularity with
$\Compl'(X;x)=66$ is factorial. For a three-dimensional klt germ
with standard coefficients on a variety which is not
$\QQ$-factorial at the given point we have $\Compl'(X,B;x)\leqslant54$,
see Corollary~\ref{localgap}.

A variety of Fano type is \emph{non-exceptional} if the zero
boundary admits a non-klt $\QQ$-complement.
For a non-exceptional threefold $X$ of Fano type, Birkar and Liu
proved the bound $\Compl(X,0)<4\cdot42!\cdot84^{128\cdot42^5}$
\cite[Theorem~6.1]{BL}.

\begin{theorem}\label{global}
Let $X$ be a non-exceptional threefold of Fano type. Then the least
index of a non-klt complement of $(X,0)$ is at most $66$.
The bound is sharp, even among non-exceptional $\mathbb Q$-factorial klt Fano threefolds of Picard number one.
\end{theorem}

\noindent\textbf{Acknowledgements.} We thank Professor Vyacheslav Shokurov
for his comments on the manuscript. 
The author used OpenAI's ChatGPT 6.2 and 6.3
to develop and check mathematical arguments, locate references, and
prepare parts of the manuscript. The author takes full responsibility
for its contents.

\section{Preliminaries}\label{reduction}

In this section, we fix the conventions for pairs and complements and
study the cyclic cover associated to a minimal complement of a pair.

\subsection*{Pairs and singularities}

A \emph{pair} $(X,B)$ consists of a normal variety $X$ and a boundary
$B$ such that $K_X+B$ is $\RR$-Cartier. A boundary is an effective
$\RR$-divisor with coefficients at most one. We call the coefficients
of $B$ \emph{standard} if they belong to
\[
 \Phi_{\rm sm}=\{1-1/m\mid m\in\ZZ_{>0}\}\cup\{1\}.
\]

Let $f\colon Y\to X$ be a proper birational morphism from a normal
variety and let $E$ be a prime divisor on $Y$. With compatible
canonical divisors, write $K_Y+B_Y=f^*(K_X+B)$. The log discrepancy
of $E$ with respect to $(X,B)$ is
\[
 a(E,X,B)=1-\operatorname{coeff}_E B_Y.
\]
A pair is log canonical (lc) if $a(E,X,B)\geqslant0$ for every prime
divisor $E$ over $X$, and Kawamata log terminal (klt) if $a(E,X,B)>0$
for every such $E$. An lc pair is purely log terminal (plt) if
$a(E,X,B)>0$ for every exceptional prime divisor $E$ over $X$.
For an $\RR$-divisor $B$ with $K_X+B$ $\RR$-Cartier, $(X,B)$ is
sub-klt if $a(E,X,B)>0$ for every prime divisor $E$ over $X$.
An \emph{lc place} is a prime divisor $E$ over $X$ with $a(E,X,B)=0$.
For a closed point $x\in X$, the minimal log discrepancy
$\operatorname{mld}_x(X,B)$ is the infimum of $a(E,X,B)$ over prime
divisors $E$ with center $x$ on $X$.

A $\QQ$-Gorenstein variety $X$ is canonical or terminal when the log
discrepancies of exceptional prime divisors over $X$ with respect to
$(X,0)$ are at least $1$ or greater than $1$, respectively.
A projective variety is \emph{of Fano type} if it admits a klt boundary
with ample log anticanonical divisor.

\subsection*{Complements}

Let $X$ be a normal variety and $B$ a boundary on $X$. We write
$\sim$ for linear equivalence and $\sim_{\mathbb F}$ for
$\mathbb F$-linear equivalence, where $\mathbb F=\QQ$ or $\RR$.
An \emph{$\mathbb F$-complement} of $(X,B)$ is a boundary
$\Theta\geqslant B$ with coefficients in $\mathbb F$ such that
$(X,\Theta)$ is lc and $K_X+\Theta\sim_{\mathbb F}0$.
We call $(X,B)$ \emph{$\FF$-complementary} if it admits an
$\FF$-complement.

\begin{definition}\label{ncomplement}
For a positive integer $n$, an \emph{$n$-complement} of $(X,B)$ is
a boundary $\Theta$ satisfying the following conditions.
\begin{enumerate}
\item $(X,\Theta)$ is log canonical.
\item $n(K_X+\Theta)\sim0$.
\item $n\Theta\geqslant n\lfloor B\rfloor+\lfloor(n+1)\{B\}\rfloor$,
where $\{B\}=B-\lfloor B\rfloor$.
\end{enumerate}
\end{definition}

An $n$-complement is \emph{monotonic} if $\Theta\geqslant B$.
For every boundary $B$ we have
\[
 n\lfloor B\rfloor+\lfloor(n+1)\{B\}\rfloor\leqslant\lceil nB\rceil,
\]
with equality when $B$ has standard coefficients. If $\Theta$ satisfies
condition~(2) of Definition~\ref{ncomplement}, then $n\Theta$ is integral.
Thus for standard coefficients of $B$, condition~(3) is equivalent to
$\Theta\geqslant B$ \cite[Definition~2.10]{BL}.

For a germ $(X,B;x)$, the conditions of Definition \ref{ncomplement} are imposed on a neighborhood
of~$x$. When an $n$-complement exists, we denote its least possible
index by $\Compl(X,B)$ in the projective case and by $\Compl(X,B;x)$
for a germ. We call an $n$-complement attaining the least index
minimal. For a germ, $\Compl'(X,B;x)$ denotes the least index among
complements that are non-klt at $x$.

\begin{lemma}\label{rationalcomplement}
Let $(X,B)$ be a projective pair where $B$ has rational coefficients. If
$(X,B)$ admits an $\RR$-complement, then $(X,B)$ admits a
$\QQ$-complement.
\end{lemma}

\begin{proof}
For an $\RR$-complement $\Theta$, write
$K_X+\Theta=\sum_j c_j\divi(f_j)$ with $c_j\in\RR$ and
$f_j\in\CC(X)^*$. Keep the functions $f_j$ fixed and vary the
coefficients. The condition that the resulting boundary dominates
$B$ and the inequalities for log canonicity on a log
resolution define a rational polyhedron
(cf.~\cite[(1.3.2)]{ShoFlips}). The polyhedron contains $(c_j)$,
so a rational point in it gives a $\QQ$-complement.
\end{proof}

Thus, for a pair $(X, B)$ where $B$ has rational coefficients, the existence of an $\RR$-complement
is equivalent to the existence of monotonic $n$-complements for
infinitely many $n$. Indeed, a $\QQ$-complement gives an $n$-complement
for every multiple $n$ of its index. %For real coefficients over a
%morphism of weak Fano type, Shokurov proved the corresponding
%equivalence for $n$-complements in the usual sense
%\cite[Theorem~1]{Sho20}.

Birkar proved uniform boundedness for pairs of Fano type with
hyperstandard coefficients and nef log anticanonical divisor
\cite[Theorem~1.7]{Bir}. Han, Liu and Shokurov proved uniform
boundedness for $\RR$-complementary pairs of Fano type with
coefficients in a set satisfying the descending chain condition
\cite[Theorem~1.8]{HLS}.
For $\RR$-complementary surface pairs with arbitrary real coefficients,
Chen, Han and Xue proved boundedness for complements in \cite[Theorem~1.3]{CHX}. Zeng obtained boundedness
with additional divisibility and approximation conditions on the
index \cite[Theorem~1.4]{Zeng}. 
He and Shokurov computed gaps of log canonical, anticanonical and
$\RR$-complementary thresholds on surfaces for a hyperstandard
coefficient set associated with the regular complement indices
\cite[Corollary~1.5, Theorems~1.6--1.7 and \S~3.8]{HS}.

For a projective pair $(X,B)$ put $A=-(K_X+B)$ and
\[
 D_j=\lfloor jA\rfloor=-jK_X-\lceil jB\rceil,\qquad
 h_j=h^0(X,\OOO_X(D_j)).
\]

\begin{lemma}\label{exceptional}
Let $(X,B)$ be an exceptional projective pair with standard
coefficients. Then $(X,B+G)$ is klt for every effective
$\QQ$-divisor $G\qq A$. In particular,
\[
 \Compl(X,B)=\min\{j>0\mid h_j>0\}.
\]
\end{lemma}

\begin{proof}
Fix a $\QQ$-complement $\Theta$ of $(X,B)$. Both $K_X+\Theta$ and $K_X+B+G$
are $\QQ$-linearly trivial. On a common log resolution, log canonicity
along the segment joining $\Theta$ and $B+G$ is given by finitely many
rational linear inequalities. If $(X,B+G)$ is not klt, the first point
on the segment where a corresponding log discrepancy vanishes gives
a non-klt $\QQ$-complement, contrary to exceptionality.
If $F\geqslant0$ and $F\sim D_j$, then
$\Theta=(F+\lceil jB\rceil)/j$ satisfies $\Theta\geqslant B$
and $j(K_X+\Theta)\sim0$. Since $\Theta-B\geqslant0$ and
$\Theta-B\qq A$, the pair $(X,\Theta)$ is klt by the first
part of the proof. Thus $\Theta$ is a $j$-complement.
Conversely, a $j$-complement $\Theta$ gives the effective divisor
$j\Theta-\lceil jB\rceil\sim D_j$.
\end{proof}

\subsection*{Cyclic covers}
We construct a cyclic cover associated to a minimal complement of a pair. 
\begin{lemma}\label{cover}
Let $(X,B)$ be an exceptional projective pair with standard
coefficients and let $\Theta$ be a minimal complement. Put
$n=\Compl(X,B)$. Let $\pi\colon V\to X$ be the cyclic cover associated
with $K_X+\Theta$ and let $\mu\colon Y\to V$ be any resolution. Define
$\Theta_Y$ by $K_Y+\Theta_Y=(\pi\circ\mu)^*(K_X+\Theta)$, with
compatible canonical divisors. Then the following hold.
\begin{enumerate}
\item The cover $\pi$ has degree $n$.
\item We have $p_g(Y)=1$, and the deck group of $\pi$ acts faithfully
on $H^0(Y,K_Y)$ via its birational action on $Y$. The divisor
$\Theta_Y$ is integral and nonpositive.
\item Every nonzero $\omega\in H^0(Y,K_Y)$ has divisor $-\Theta_Y$,
and $\omega^{\otimes n}$ is the pullback of a rational $n$-canonical
form on $X$ with divisor $-n\Theta$.
\end{enumerate}
\end{lemma}

\begin{proof}
Choose a rational top form $\eta$ on $X$ with divisor $K_X$ and
$f\in\CC(X)^\times$ with $\divi_X f=n(K_X+\Theta)$. Then
$\CC(V)=\CC(X)(u)$ with $u^n=f$.
Since $\CC(X)$ contains the $n$th roots of unity, $\CC(V)/\CC(X)$ is
Galois. Its Galois group acts on $u$ by multiplication by the $m$th
roots of unity, where $m=\deg\pi$. Thus $u^m\in\CC(X)$ and
$\divi_X(u^m)=m(K_X+\Theta)$, so $\Theta$ is an $m$-complement.
By minimality, $m=n$.

Write $h=\pi\circ\mu$ and take the canonical divisors on $V$ and $Y$
from the pullbacks of $\eta$. Define $\Theta_V$ by
$K_V+\Theta_V=\pi^*(K_X+\Theta)$. Since $(X,\Theta)$ is klt,
$(V,\Theta_V)$ is sub-klt by \cite[Proposition~3.16]{Kol}, and so is
$(Y,\Theta_Y)$ by crepancy. As $u^n=h^*f$, we have
\[
 K_Y+\Theta_Y=\mu^*(K_V+\Theta_V)=\divi_Y u.
\]
The integral divisor $\Theta_Y$ has coefficients less than one, hence
$\Theta_Y\leqslant0$. Thus $\tau=h^*\eta/u$ is regular with divisor
$-\Theta_Y$. For a $n$th root of unity $\xi$, the deck transformation
$u\mapsto\xi u$ of $\pi$ multiplies $\tau$ by $\chi(\xi)=\xi^{-1}$.

By birational invariance of regular top forms, we may take $\mu$ equivariant
to compute $H^0(Y,K_Y)$. Let $\alpha$ be a nonzero regular top form on $Y$
with character $\chi^i$, $1\leqslant i\leqslant n$. On $V$, the invariant
function $\alpha u^i/\pi^*\eta$ equals $\pi^*g$ for some
$g\in\CC(X)^\times$.
By regularity of $\alpha$ on $Y$ and the ramification formula, we have
\[
 0\leqslant\mu_*\divi_Y\alpha=\divi_V\alpha
 =\pi^*\bigl(\divi_X g+(1-i)K_X-i\Theta\bigr)+R_\pi.
\]
Here $R_\pi$ is the ramification divisor and $\pi^*$ denotes the 
pullback of Weil divisors. At a prime divisor $F$ on $V$ over a prime
divisor $E$ on $X$, with ramification index $e$, the inequality reads
$0\leqslant e(d_E-i\theta_E)+e-1$, where $d_E$ and $\theta_E$ are the
coefficients of $\divi_X g+(1-i)K_X$ and $\Theta$ along $E$, respectively.
Since $d_E$ is integral, $d_E\geqslant\lfloor i\theta_E\rfloor$. Thus
$\divi_X g+(1-i)K_X\geqslant\lfloor i\Theta\rfloor$.
For $i=1$, this gives $g\in\CC^\times$ since $\lfloor\Theta\rfloor=0$.
For $2\leqslant i\leqslant n$, the standard coefficients of the klt pair
$(X,B)$ give $\lfloor i\Theta\rfloor\geqslant\lfloor iB\rfloor
=\lceil(i-1)B\rceil$. Hence $g\in H^0(X,\OOO_X(D_{i-1}))=0$ by
Lemma~\ref{exceptional} and minimality of $n$, a contradiction.

Therefore $H^0(Y,K_Y)=\CC\tau$ on any resolution. For $\omega=c\tau$
with $c\in\CC^\times$, we have $\divi_Y\omega=-\Theta_Y$ and
\[
 \omega^{\otimes n}=h^*\left(\frac{c^n\eta^{\otimes n}}{f}\right),
 \qquad \divi_X\left(\frac{c^n\eta^{\otimes n}}{f}\right)=-n\Theta.
\]
The proof is completed. 
\end{proof}

\section{Surface automorphisms}\label{lattices}

In this section, we bound the orders of automorphisms acting faithfully
on the two-forms of smooth minimal surfaces with $p_g=1$. We then use these
restrictions to prove Theorem~\ref{main}.

For a smooth projective surface $Y$, the N\'eron--Severi
group modulo torsion embeds as a primitive sublattice
$\NS(Y)\subseteq H^2(Y,\ZZ)/\mathrm{tors}$. The transcendental lattice
$T$ is the orthogonal complement of $\NS(Y)$ in
$H^2(Y,\ZZ)/\mathrm{tors}$ with respect to the intersection form.

\begin{lemma}\label{totient}
Let $Y$ be a smooth minimal projective surface with $p_g(Y)=1$.
Let $g$ be an automorphism of $Y$ of finite order $n$ acting on
$H^0(Y,K_Y)$ by a primitive $n$th root of unity.
Then $\varphi(n)\leqslant20$. If $n=60$ or $66$, then $q(Y)=0$,
$\rk T=\varphi(n)$ and the characteristic polynomial of $g^*|_T$ is
the cyclotomic polynomial $\Phi_n$.
\end{lemma}

\begin{proof}
Since $p_g(Y)>0$, choose an effective divisor $D\sim K_Y$. If an
irreducible curve $C$ satisfies $K_Y\cdot C<0$, then $D\cdot C<0$
forces $C$ to be a component of $D$ with $C^2<0$. By adjunction,
$C^2+K_Y\cdot C=2p_a(C)-2\geqslant-2$. Hence $C^2=-1$ and
$p_a(C)=0$, so $C$ is a $(-1)$-curve, contrary to minimality of $Y$.
Thus $K_Y$ is nef and $K_Y^2=K_Y\cdot D\geqslant0$.

By Noether's formula
\begin{equation}\label{betti}
 b_2(Y)=22-8q(Y)-K_Y^2.
\end{equation}
The orthogonal complement $T\otimes\QQ$ of $\NS(Y)\otimes\QQ$ in
$H^2(Y,\QQ)$ is a Hodge substructure preserved by $g^*$. Since $g$ has
finite order, $T\otimes\QQ$ is the direct sum of the kernels of
$\Phi_d(g^*)$ for $d\mid n$.
For $d<n$ each kernel has type $(1,1)$, since the eigenvalues on
$H^{2,0}(Y)$ and $H^{0,2}(Y)$ have order $n$. By the Lefschetz
theorem on $(1,1)$-classes such a kernel lies in $\NS(Y)\otimes\QQ$,
whose intersection with $T\otimes\QQ$ is zero by the Hodge index
theorem. Since $T\otimes\CC$ contains $H^{2,0}(Y)$, the
characteristic polynomial of $g^*|_T$ is a positive power of $\Phi_n$.

In particular, $\rk T$ is a positive multiple of $\varphi(n)$.
Since $\rho(Y)\geqslant1$, equation~\eqref{betti} gives
\[
 \varphi(n)\leqslant\rk T\leqslant b_2(Y)-1\leqslant21-8q(Y).
\]
Thus $\varphi(n)\leqslant20$, since $\varphi(n)=1$ for $n=1,2$
and is even for $n>2$. For $n=60$ and $66$ we have $\varphi(n)=16$
and $20$, respectively, so the same bound forces $q(Y)=0$ and
$\rk T=\varphi(n)$.
\end{proof}

\begin{lemma}\label{sixty}
Suppose that $Y$ and $g$ satisfy the hypotheses of Lemma~\ref{totient}.
Then the order $n$ of $g$ is different from $60$.
\end{lemma}

\begin{proof}
Assume that $n=60$ and put $k=K_Y^2\geqslant0$.
By Lemma~\ref{totient} and \eqref{betti}, we have $b_2(Y)=22-k$.
The intersection form on $H^2(Y,\ZZ)/\mathrm{tors}$ is unimodular
by Poincar\'e duality and has positive index $1+2p_g(Y)=3$ by the
Hodge index theorem. Thus
\[
 L=(H^2(Y,\ZZ)/\mathrm{tors})\oplus\langle-1\rangle^k
\]
is unimodular of signature $(3,19)$. Extend $g^*$ by the identity on
the new summands with generators
$e_i$. The fixed vector $w=K_Y+\sum_i e_i$ is characteristic for
$L$ and has square zero.

If $L$ is even, set $L'=L$. If $L$ is odd, set
\[
 L_0=\{x\in L\mid (x,w)\in2\ZZ\},
 \qquad L'=L_0+\ZZ(w/2).
\]
The lattice $L'$ is even since $L_0$ is even, $(w/2,L_0)\subseteq\ZZ$
and $w^2=0$. Since $L$ is odd and $w$ is characteristic, $w$ pairs
oddly with some vector of $L$, so $[L:L_0]=2$ and $w/2\notin L$.
As $w\in L_0$, we have $[L':L_0]=2$. Thus $L'$ is unimodular.

In either case $g^*$ preserves $L'$. Its characteristic polynomial
is $\Phi_{60}C'$ with $C'$ a product of cyclotomic polynomials.
By Lemma~\ref{totient}, $\ker\Phi_{60}(g^*)$ on $L'\otimes\QQ$
is $T\otimes\QQ$, since the remaining six dimensions cannot contain
another factor $\Phi_{60}$. The Hodge index theorem gives signature
$(2,14)$ on $T$, contrary to \cite[Proposition~12.2]{BF}.
\end{proof}

\begin{proof}[Proof of Theorem~\ref{main}]
If $(S,B)$ is not exceptional, it admits an $n$-complement for some
$n\in\{1,2,3,4,6\}$ by \cite[Proposition~5.3]{BL}
(cf.~\cite[Inductive Theorem~2.3]{Sho} and \cite[Theorem~8.3.1]{Pro}).
Hence $\Compl(S,B)\leqslant6$.
For an exceptional pair, let $V\to S$ be the cyclic cover of
Lemma~\ref{cover} for a minimal complement, and let $Y$ be a
smooth minimal model of a resolution of $V$. The deck group
$\boldsymbol\mu_{\Compl(S,B)}$ of $V\to S$ acts by birational
self-maps of $Y$. Since $p_g(Y)=1$, we have $\kappa(Y)\geqslant0$.
Every birational self-map of a smooth minimal surface of nonnegative
Kodaira dimension is biregular.
Applying Lemmas~\ref{totient} and~\ref{sixty} to a generator gives
$\varphi(\Compl(S,B))\leqslant20$ and $\Compl(S,B)\ne60$.

Conversely, \cite[Proposition~3.2]{Mas} realizes every such $n$ as
the index of a projective klt log Calabi--Yau surface pair $(S,B)$
with standard coefficients. Every complement equals $B$, since the
difference is effective and numerically trivial. Hence $\Compl(S,B)=n$.
\end{proof}

The least common multiple of the indices in Theorem~\ref{main} is
the least positive integer $N$ for which every pair in the theorem
has an $N$-complement. Indeed, a multiple of a complement index is
again a complement index. Conversely, for each log Calabi--Yau pair
realizing an index $n$, every complement index is divisible by $n$.

\section{Cover at index 66}\label{maximal}

In this section, we show that the cyclic cover associated with a
minimal $66$-complement has a K3 minimal model and that the complemented
pair is crepant birational to a plane pair supported on four lines.

\begin{proposition}\label{k3}
Let $Y$ be a smooth minimal projective surface with $p_g(Y)=1$.
Suppose that an automorphism $g$ of order $66$ acts on $H^0(Y,K_Y)$
by a primitive $66$th root of unity. Then $Y$ is a K3 surface.
\end{proposition}

\begin{proof}
By Lemma~\ref{totient} and \eqref{betti}, we have $q(Y)=0$ and
$
 \rho(Y)+K_Y^2=2.
$
In particular, $K_Y^2=0$ or $1$. Put $\sigma=g^{33}$.
The involution $\sigma$ acts by $-1$ on $T$.

Suppose that $K_Y^2=1$. Then $\rho(Y)=1$ and $\sigma$ fixes
$\NS(Y)\otimes\QQ$, since it fixes the nonzero class of $K_Y$.
By Serre duality $\sigma$ acts by $-1$ on $H^2(Y,\OOO_Y)$.
Write the fixed locus as the disjoint union of a smooth divisor $R$
and $k$ isolated points. The holomorphic and topological Lefschetz
formulas \cite[(2.1) and~(2.2)]{CMLP} give
\[
 k-K_Y\cdot R=4(1-1)=0,\qquad
 k-K_Y\cdot R-R^2=2+1-20=-17.
\]
Hence $R^2=17$. Since $\rho(Y)=K_Y^2=1$, we have
$R^2=(K_Y\cdot R)^2$, a contradiction.

Suppose that $\kappa(Y)=1$. The Iitaka fibration
$f\colon Y\to\PP^1$ is a genus one fibration, with rational base
since $q(Y)=0$. By abundance a divisible multiple of $K_Y$ is
the pullback of a divisor on $\PP^1$. Let $F$ be a general fiber
of $f$. The classes of $F$ and of a
$g$-invariant ample divisor span $\NS(Y)\otimes\QQ$. Hence $g$ acts
trivially on $\NS(Y)$. Put $\tau=g^{22}$. The eigenvalues of $\tau$ on
$T\otimes\CC$ are the two primitive cube roots of unity, each of
multiplicity ten. By the topological Lefschetz formula,
\[
 e(\Fix(\sigma))=2+2-20=-16,\qquad
 e(\Fix(\tau))=2+2-10=-6.
\]
Each fixed locus therefore contains a curve of genus at least two.
Such a curve is horizontal for $f$, since a component $C$ of a fiber
of $f$ satisfies $K_Y\cdot C=0$ and $C^2\leqslant0$. Thus $\sigma$
and $\tau$ act trivially on $\PP^1$.

Let $C$ be the generic fiber of $f$ over $K=\CC(\PP^1)$. The
restrictions of $\sigma$ and $\tau$ to $C$ have orders two and three,
since $K(C)=\CC(Y)$. Both restrictions have geometric fixed points
by the existence of horizontal fixed curves. By Riemann--Hurwitz,
their fixed divisors $R_\sigma$ and $R_\tau$ on $C$ have degrees four
and three, respectively. Thus $R_\sigma-R_\tau$ has degree one,
and Riemann--Roch over $K$ gives an effective divisor of degree one
in its linear equivalence class. The resulting $K$-rational point
of $C$ extends to a section of $f$ by properness.

The fibration $f$ is relatively minimal because $Y$ is minimal, and
it has a singular fiber because $e(Y)=24$ by \eqref{betti}.
The canonical bundle formula for an elliptic surface with section
\cite[Theorem~6.8]{SS} gives $K_Y\sim(\chi(\OOO_Y)-2)F\sim0$,
contrary to $\kappa(Y)=1$. 
Since $K_Y^2=0$ excludes the general type case on a minimal surface,
we are left with $\kappa(Y)=0$. Since $p_g(Y)=1$, an effective
canonical divisor is linearly trivial by abundance
\cite[Theorem~1.1]{Fuj12}. Together with
$q(Y)=0$ this proves the assertion.
\end{proof}

\begin{proposition}\label{fourlines}
Let $(S,B)$ be a projective log canonical surface pair with standard
coefficients and $\Compl(S,B)=66$, and let $\Theta$ be a
$66$-complement. Then $(S,\Theta)$ is crepant birational to
\begin{equation}\label{model}
 \left(\PP^2,\Delta=\frac12 L_1+\frac23 L_2+
             \frac{10}{11}L_3+\frac{61}{66}L_4\right),
\end{equation}
where $L_1,L_2,L_3,L_4$ are lines in general position.
\end{proposition}

\begin{proof}
For the four lines in \eqref{model}, Proposition~\ref{extremalrings}
shows that $\Delta$ is a minimal complement of the plane pair in
Example~\ref{plane}, with $B_{\PP^2}=\Delta-L_4/858$. The pairs $(S,B)$ and $(\PP^2,B_{\PP^2})$
are exceptional by \cite[Proposition~5.3]{BL}, since both have minimal
complement index $66$.

Apply Lemma~\ref{cover} to the minimal complements $\Theta$ and $\Delta$
of $(S,B)$ and $(\PP^2,B_{\PP^2})$, respectively.
Let $Y$ and $Y_{\mathrm{pl}}$ be smooth minimal models of resolutions
of the cyclic covers associated with $\Theta$ and $\Delta$,
respectively. Their deck groups $G$ and $G_{\mathrm{pl}}$ act on
the minimal models as in the proof of Theorem~\ref{main}. The
groups have order $66$ and act faithfully on
the spaces of holomorphic two-forms. Thus $Y$ and $Y_{\mathrm{pl}}$
are K3 surfaces by Proposition~\ref{k3}.

By Keum's classification \cite[Theorem~0.1]{Keum}, there is an
isomorphism $\iota\colon Y\to Y_{\mathrm{pl}}$ conjugating $G$ to
$G_{\mathrm{pl}}$. Its pullback identifies
$\CC(\PP^2)=\CC(Y_{\mathrm{pl}})^{G_{\mathrm{pl}}}$ with
$\CC(S)=\CC(Y)^G$ and gives a birational map $\phi\colon S\dashrightarrow\PP^2$.
Choose a nonzero holomorphic two-form $\omega_{\mathrm{pl}}$ on
$Y_{\mathrm{pl}}$ and put $\omega=\iota^*\omega_{\mathrm{pl}}$.
By Lemma~\ref{cover}, $\omega^{\otimes66}$ descends to a rational
$66$-canonical form $s$ on $S$ with divisor $-66\Theta$, and
$\omega_{\mathrm{pl}}^{\otimes66}$ descends to a form $s_{\mathrm{pl}}$
on $\PP^2$ with divisor $-66\Delta$. Both $s$ and $\phi^*s_{\mathrm{pl}}$
pull back to $\omega^{\otimes66}$ on $Y$, so $s=\phi^*s_{\mathrm{pl}}$.
Let $p\colon Z\to S$ and $q\colon Z\to\PP^2$ resolve $\phi$.
Choose $K_S$ and $K_{\PP^2}$ as the divisors of the same rational
two-form $\eta$ on the common function field. Since $p^*s=q^*s_{\mathrm{pl}}$,
we have
\[
 p^*(K_S+\Theta)
 =-\frac{1}{66}\divi_Z\!\left(\frac{p^*s}{\eta^{\otimes66}}\right)
 =q^*(K_{\PP^2}+\Delta).
\]
The proof is completed. 
\end{proof}

\section{Boundary at index 66}\label{boundary}

In this section, we show that at minimal complement index $66$, the
boundary on a surface has components with coefficients $1/2,2/3,10/11$ and every
plane curve distinct from the four boundary lines has divisorial
center on the surface.

Let $(S,B)$ be a projective log canonical surface pair with standard
coefficients and $\Compl(S,B)=66$. Fix a $66$-complement $\Theta$.
Proposition~\ref{fourlines} gives a crepant birational map
$\phi\colon(S,\Theta)\dashrightarrow(\PP^2,\Delta)$, where $\Delta$
is the divisor in \eqref{model}.
We say that a divisorial valuation is \emph{on} a model if its center
is a prime divisor on that model. For any prime divisor $E$ over
$\PP^2$, put $a_E=a(E,\PP^2,\Delta)=a(E,S,\Theta)$. If $E$ is
on $S$, write
$
 a(E,S,B)=1/m_E.
$
Here $m_E$ is a positive integer, possibly equal to one, and
$0<a_E\leqslant 1/m_E$.

\begin{lemma}\label{rays}
Let $\Delta$ be the divisor in \eqref{model}, and let $E$ be a
prime divisor over $\PP^2$ with $a(E,\PP^2,\Delta)\leqslant1$.
Then either $E$ is a curve on $\PP^2$, or it appears on a surface
obtained by successive blowups at crossings of the reduced total
transform of the four lines. If $E$ is one of the four lines or one
of these exceptional divisors, write
\[
 r_E=(a,b,p,q)=
 (\ord_E L_1,\ord_E L_2,\ord_E L_3,\ord_E L_4).
\]
Then $r_E$ is primitive, has at most two nonzero entries, and
\begin{equation}\label{weights}
 66a(E,\PP^2,\Delta)=33a+22b+6p+5q.
\end{equation}
If $E$ is exceptional, $\ord_E$ is monomial in local equations of
the two lines through its center on $\PP^2$.
\end{lemma}

\begin{proof}
Use the definition of $r_G$ for all prime divisors $G$ over $\PP^2$.
On a composition $\lambda\colon W\to\PP^2$ of point blowups, let $D_W$
be the reduced union of the strict transforms of the $L_i$ and the
$\lambda$-exceptional curves. The divisor $D_W$ has simple normal
crossings. Blowing up a point on the components $E_1,\ldots,E_k$
of $D_W$ gives an exceptional curve $F$ with
\[
 a_F=2-k+\sum_{j=1}^k a_{E_j},\qquad
 r_F=\sum_{j=1}^k r_{E_j}.
\]
Indeed, the crepant transform of $\Delta$ has coefficient $1-a_{E_j}$
on $E_j$, and the relative canonical divisor of the blowup is $F$.
The second formula follows from pulling back each $\lambda^*L_i$.

Starting from $W_0=\PP^2$, let $W_\ell\to W_{\ell-1}$ be the blowup
of the successive center $P_\ell$ of $E$ and let $F_\ell$ be its
exceptional curve. If $P_\ell$ lies outside
$D_{W_{\ell-1}}$, then $a_{F_\ell}=2$. If $P_\ell$ lies on just one
component $G$ of $D_{W_{\ell-1}}$, then $a_{F_\ell}=1+a_G>1$, since
$(\PP^2,\Delta)$ is klt. The next center $P_{\ell+1}$ lies on $F_\ell$,
so the first blowup formula gives $a_{F_{\ell+1}}>a_{F_\ell}$.
Since the last exceptional curve is $E$, the bound $a_E\leqslant1$
forces every center to be a crossing of the reduced total
transform of the four lines.

Write $P_1=L_i\cap L_j$ and choose affine coordinates $u,v$ centered
at $P_1$ with $L_i=\{u=0\}$ and $L_j=\{v=0\}$. The blowups over
$P_1$ are at crossings of the total transform of $\{uv=0\}$, so
they are toric in these coordinates. For each exceptional divisor
$G$ in this sequence put $\alpha_G=\ord_G u$ and $\beta_G=\ord_G v$,
so $r_G=\alpha_Ge_i+\beta_Ge_j$. For every nonzero polynomial
$f=\sum_{s,t}c_{st}u^sv^t$, the toric valuation is given by
\[
 \ord_G f=\min_{c_{st}\ne0}(s\alpha_G+t\beta_G).
\]
The initial ray generators are $e_i,e_j$. Blowing up the crossing
of components with vectors $r_{G_1},r_{G_2}$ inserts the vector
$r_{G_1}+r_{G_2}$ between them. Thus every adjacent pair of ray
generators remains a basis of $\ZZ e_i\oplus\ZZ e_j$. In particular,
$r_E$ is primitive and is supported on $\{i,j\}$.
Equation \eqref{weights} holds on the four lines by \eqref{model}
and is preserved by the two blowup formulas with $k=2$.
\end{proof}

Let $\Delta'$ be a rational divisor on $\PP^2$ such that
$j(K_{\PP^2}+\Delta')\sim0$. Denote by $\Delta'_S$ the crepant
transform on $S$, defined by pulling back to a common resolution
and pushing forward to $S$. We have $j(K_S+\Delta'_S)\sim0$.
In particular, for $0<j<66$ the inequalities
\begin{equation}\label{test}
 a(E,\PP^2,\Delta')\leqslant1/m_E
 \qquad\text{for all prime divisors }E\text{ on }S
\end{equation}
cannot hold simultaneously. Otherwise $\Delta'_S\geqslant B$ and
Lemma~\ref{exceptional} gives a $j$-complement. This argument also
applies if some coefficients of $\Delta'$ are negative.

For $\mathbf x=(x_1,x_2,x_3,x_4)$ with $\sum_{i=1}^4 x_i=1$ write
$\Delta(\mathbf x)=\sum_{i=1}^4(1-x_i)L_i$. If $j\mathbf x$ is integral,
then $j(K_{\PP^2}+\Delta(\mathbf x))\sim0$. For the four lines and the
monomial exceptional divisors of Lemma~\ref{rays}, the log discrepancy
with respect to $(\PP^2,\Delta(\mathbf x))$ is $\mathbf x\cdot r_E$.

\begin{proposition}\label{forced}
Let $(S,B)$ be a projective log canonical surface pair with standard
coefficients and $\Compl(S,B)=66$. Let $\Theta$ be a $66$-complement and
$\phi\colon(S,\Theta)\dashrightarrow(\PP^2,\Delta)$ a crepant birational
map, where $\Delta$ is given by \eqref{model}. Then $L_1,L_2,L_3$ have
divisorial centers on $S$ via $\phi$, with coefficients $1/2,2/3,10/11$
in $B$, respectively. Moreover, at least one of the following holds.
\begin{enumerate}
\item\label{casew} The valuation of $L_4$ is on $S$ and the
corresponding coefficient of $B$ is $12/13$.
\item\label{casev} The monomial valuation with vector $(0,0,1,12)$ is on $S$.
\end{enumerate}
\end{proposition}

\begin{proof}
Put $\mathbf w=(33,22,6,5)$. For $j=1,2,54$ take
\[
 j\mathbf x=\left\lfloor\frac{j+1}{66}\mathbf w\right\rfloor
 =
 \begin{cases}
 (1,0,0,0)&\text{if }j=1,\\
 (1,1,0,0)&\text{if }j=2,\\
 (27,18,5,4)&\text{if }j=54.
 \end{cases}
\]
In each case the sum of the entries is $j$.
A curve distinct from the four lines has log discrepancy one for
both plane pairs. Hence \eqref{test} fails for some $E$ with vector
$r_E$. Writing $m=m_E$ we obtain
\[
 j+1\leqslant m(j\mathbf x)\cdot r_E
 \leqslant\frac{j+1}{66}m\mathbf w\cdot r_E
 \leqslant j+1.
\]
Thus $r_E$ is supported on coordinates for which no rounding occurred.
For each $j$ there is only one such coordinate, corresponding to
$L_1,L_2,L_3$, respectively. Since $m\mathbf w\cdot r_E=66$,
we obtain the asserted coefficients of $B$.

Now take $12\mathbf x=(6,4,1,1)$. For a divisor $E$ for which
\eqref{test} fails we have $m(12\mathbf x)\cdot r_E\geqslant13$.
Since $\mathbf w=5(12\mathbf x)+(3,2,1,0)$ and
$m\mathbf w\cdot r_E\leqslant66$, this gives
\[
 m(3a+2b+p)\leqslant1.
\]
We have $a=b=0$. If $p=0$, primitivity gives $q=1$, so $E=L_4$.
The inequalities $m(12\mathbf x)\cdot r_E\geqslant13$ and
$m\mathbf w\cdot r_E\leqslant66$ give $13\leqslant m\leqslant66/5$.
If $p>0$, then $m=p=1$ and the same inequalities give
$1+q\geqslant13$ and $6+5q\leqslant66$, so $q=12$.
\end{proof}

\begin{lemma}\label{ordinary}
Let $C\subset\PP^2$ be an irreducible curve other than
$L_1,\ldots,L_4$. Then $\ord_C$, viewed as a valuation of $\CC(S)$
via $\phi$, has divisorial center on $S$.
\end{lemma}

\begin{proof}
Suppose that $\ord_C$ has no divisorial center on $S$ and put
$d=\deg C$. Consider
\[
 \Delta'=\frac12L_1+\frac23L_2+L_3+L_4-\frac1{6d}C.
\]
We have $6d(K_{\PP^2}+\Delta')\sim0$. To show $\Delta'_S\geqslant B$,
it suffices to check \eqref{test} for divisors on $S$ exceptional over
the plane, since the log discrepancies of plane curves other than
$C$ do not increase.

Let $E$ be such a divisor, with monomial weights $s,t$ at a crossing.
The restriction of a local equation of $C$ to either line has order
at most $d$ by B\'ezout's theorem. Thus the equation contains a pure
power of degree at most $d$ in each parameter, or has a nonzero
constant term, and $\ord_E C\leqslant d\min(s,t)$.
Over $L_1\cap L_2$, \eqref{weights} gives $s=t=m_E=1$, so the new
log discrepancy is at most $5/6+1/6=1$.
Over $L_3\cap L_4$, it is at most
$\min(p,q)/6\leqslant(6p+5q)/66\leqslant1/m_E$, with
$p=\ord_E L_3$ and $q=\ord_E L_4$.
At a crossing of $L_i$ with $L_j$, where $i\in\{1,2\}$ and
$j\in\{3,4\}$, write $s=\ord_E L_i$. The new log discrepancy is at
most $2s/3$ if $i=1$ and $s/2$ if $i=2$. In the first case
$s=m_E=1$. In the second, either $s=1$ and $m_E\leqslant2$, or
$s=2$ and $m_E=1$. This proves $\Delta'_S\geqslant B$.

Since $\Delta'_S-B\qq -(K_S+B)$, Lemma~\ref{exceptional} shows that
$(S,\Delta'_S)$ is klt. But $L_3$ has divisorial center on $S$ by
Proposition~\ref{forced}, and the coefficient there in $\Delta'_S$ is
one. This contradiction proves the lemma.
\end{proof}

\begin{lemma}\label{divisorialcenters}
Let $f\colon X\dashrightarrow U$ be a birational map between normal
projective surfaces. Suppose that each prime divisor on $U$ has
divisorial center on $X$. Then $f$ is a morphism.
\end{lemma}

\begin{proof}
Let $p\colon\Gamma\to X$ and $q\colon\Gamma\to U$ be the projections from
the normalization of the graph of $f$. If $p$ contracts a curve $C$,
then $D=q(C)$ is a curve because $(p,q)$ is finite. Since $q$ is
birational and $U$ is normal, $\ord_C=\ord_D$. The center of $\ord_D$
on $X$ is the point $p(C)$, contrary to the hypothesis. Thus $p$ is
proper, quasi-finite and birational onto the normal surface $X$, so
$p$ is an isomorphism and $f=q\circ p^{-1}$ is a morphism.
\end{proof}

\section{Extremal surface pairs}\label{equality}

In this section, we prove Theorem~\ref{extremal} and classify up to
isomorphism the pairs of minimal complement index $66$ with nef and
numerically nontrivial log anticanonical divisor. 
The next two examples give the pairs on $\PP^2$ and $\FF_1$ in
Theorem~\ref{nef}. The pair on $\PP^2$ appears in
\cite[Example~10.3.1]{Pro} and \cite[Remark~2.5]{K}. 
For a projective pair $(X,B)$, write
\[
 R(X,B)=\bigoplus_{j\geqslant0}R_j(X,B),\qquad
 R_j(X,B)=H^0(X,\OOO_X(D_j)),\qquad D_j=-jK_X-\lceil jB\rceil .
\]
The product is multiplication of sections followed by the inclusion
$\OOO_X(D_j+D_k)\subseteq\OOO_X(D_{j+k})$.

\begin{example}\label{plane}
Let $L_1,L_2,L_3,L_4$ be four lines in general position in
$\PP^2$, and put
\[
 B_{\PP^2}=\frac12 L_1+\frac23 L_2+\frac{10}{11}L_3+\frac{12}{13}L_4.
\]
For a line $H\subset\PP^2$, we have $-(K_{\PP^2}+B_{\PP^2})\qq H/858$.
By Proposition~\ref{extremalrings}, the boundary $B_{\PP^2}+L_4/858$
is a minimal $66$-complement, and the graded ring $R(\PP^2,B_{\PP^2})$
has the presentation \eqref{planering}.
\end{example}

\begin{example}\label{ruled}
Let $\lambda\colon\FF_1\to\PP^2$ be the blowup of $L_3\cap L_4$
in Example~\ref{plane}. Denote the exceptional section by $E$ and the
strict transforms of $L_1,L_2,L_3,L_4$ by $T_1,T_2,F_3,F_4$,
respectively.
On $\FF_1$ put
\[
 B_{\FF_1}=\frac56 E+\frac12 T_1+\frac23 T_2+
          \frac{10}{11}F_3+\frac{12}{13}F_4.
\]
For a fiber $F$ of the ruling, we have
\[
 -(K_{\FF_1}+B_{\FF_1})\qq \frac{F}{858}.
\]
By Proposition~\ref{extremalrings}, the boundaries $B_{\FF_1}+F_4/858$
and $B_{\FF_1}+F_3/858$ are a minimal $66$-complement and a
$78$-complement, respectively, and the graded ring $R(\FF_1,B_{\FF_1})$
has the presentation \eqref{ruledring}. The $66$-complement is the
crepant pullback of the one in Example~\ref{plane}.
\end{example}

Up to isomorphism, the pairs in the next two examples are the only
klt log Calabi--Yau surface pairs with standard coefficients and index $66$
\cite[Proposition~3.5]{ETW}.

\begin{example}\label{weightedplane}
Let $S_0=\PP(12,11,1)$, with coordinates $x,y,z$ of weights
$12,11,1$, and put
\[
 B_0=\frac12\{x+yz+z^{12}=0\}+\frac23\{x=0\}+\frac{10}{11}\{y=0\}.
\]
The pair $(S_0,B_0)$ is klt with $K_{S_0}+B_0\qq0$ and minimal
complement index $66$ \cite[Theorem~3.3]{ETW}. Its only complement
boundary is $B_0$, as shown in the proof of Corollary~\ref{allindices66}.
\end{example}

\begin{example}\label{resolvedquotient}
The index one cover of $(S_0,B_0)$ in Example~\ref{weightedplane} is
\[
 V=\{a^2+b^3+c^{11}d+d^{12}=0\}\subset\PP(6,4,1,1)
\]
by \cite[Propositions~3.6 and~3.7]{ETW}. Let $\widetilde V\to V$
be the minimal resolution of the unique node and let
$\pi_1\colon\widetilde V\to S_1$ be the quotient by the lifted
action of the deck group $\boldsymbol\mu_{66}$. Put $B_1=B_{\pi_1}$.
For the induced morphism $g\colon S_1\to S_0$ we have
$K_{S_1}+B_1=g^*(K_{S_0}+B_0)$.
\end{example}

In Example~\ref{resolvedquotient}, ramification identifies the pullbacks
of $K_{S_1}+B_1$ and $K_{S_0}+B_0$ to $\widetilde V$ with
$K_{\widetilde V}$ and the pullback of $K_V$, respectively. These
divisors agree by crepancy of the resolution of the node.

\begin{proof}[Proof of Theorem~\ref{extremal}]
Let $g\colon S\to S_0$ be a birational morphism to a $\QQ$-factorial
surface. Put $B_0=g_*B$ and $K_{S_0}=g_*K_S$, and assume
$K_S+B\leqslant g^*(K_{S_0}+B_0)$. Given a $j$-complement $\Theta_S$
of $(S,B)$, set $\Theta_0=g_*\Theta_S$ and choose
$f\in\CC(S)^\times=\CC(S_0)^\times$ with
$j(K_S+\Theta_S)=\divi_S f$. Then
\[
\begin{aligned}
 j(K_{S_0}+\Theta_0)&=g_*\divi_S f=\divi_{S_0} f,\\
 g^*\bigl(j(K_{S_0}+\Theta_0)\bigr)&=\divi_S f=j(K_S+\Theta_S).
\end{aligned}
\]
Thus $(S_0,\Theta_0)$ is log canonical by crepancy, and
$\Theta_0\geqslant B_0$, so $\Theta_0$ is a $j$-complement of $(S_0,B_0)$.
Conversely, if $\Theta_0$ is a $j$-complement of $(S_0,B_0)$, its
crepant pullback $\Theta_S$ satisfies
\[
 \Theta_S-B=g^*(K_{S_0}+B_0)-(K_S+B)+g^*(\Theta_0-B_0)\geqslant0.
\]
Thus $\Theta_S$ is a $j$-complement of $(S,B)$, and the minimal indices
agree. In particular, a morphism to any of
the three pairs in the theorem gives $\Compl(S,B)=66$.

Assume $\Compl(S,B)=66$ and fix $\Theta$ and $\phi$ as in
Section~\ref{boundary}.
Suppose first that the monomial valuation with vector $(0,0,1,12)$ is on $S$.
Choose affine coordinates $u,v$ on $\PP^2\setminus L_4$ in which
$L_1,L_2,L_3$ have equations $u+v+1=0$, $u=0$ and $v=0$.
Identify this chart with $z\ne0$ on $W=\PP(12,11,1)$ via
$u=x/z^{12}$ and $v=y/z^{11}$. The local equations $v/u=yz/x$ and
$1/u=z^{12}/x$ of $L_3,L_4$ at their crossing have orders $1,12$
along $z=0$. The residue of $(v/u)^{12}/(1/u)=y^{12}/x^{11}$ is
nonconstant there, so the valuation of $z=0$ is monomial with vector
$(0,0,1,12)$. The crossing formulas of Lemma~\ref{rays} give its log
discrepancy $(6+12\cdot5)/66=1$. The other prime divisors on $W$ have
divisorial centers on $S$ by Proposition~\ref{forced} and
Lemma~\ref{ordinary}. Thus the induced map $g\colon S\to W$ is a
morphism by Lemma~\ref{divisorialcenters}. On the common chart both pushforwards agree
with $B_W$ from Example~\ref{weightedplane} by Proposition~\ref{forced},
and along $z=0$ both coefficients are zero. Thus $g_*B=g_*\Theta=B_W$ and
$K_S+B\leqslant K_S+\Theta=g^*(K_W+B_W)$.

Suppose now that the monomial valuation with vector $(0,0,1,12)$ is not on $S$.
Then $L_4$ is on $S$ with coefficient $12/13$ in $B$ by
Proposition~\ref{forced}. By Lemma~\ref{ordinary}, all plane divisors
are on $S$. Take $(U,B_U)$ from Example~\ref{ruled} if the divisor
$E$ of vector $(0,0,1,1)$ is on $S$ with $m_E=6$, and from
Example~\ref{plane} otherwise. Each prime divisor on $U$ has divisorial
center on $S$, so the induced map $g\colon S\to U$ is a morphism by
Lemma~\ref{divisorialcenters}. In the ruled case, $E$ has coefficient
$5/6$ in both $B$ and $\Theta$ by the choice of $m_E$ and
\eqref{weights}. In either case $g_*B=B_U$, and $\Theta_U=g_*\Theta$
differs from $B_U$ by $1/858$ times the strict transform of $L_4$.

For a $g$-exceptional prime divisor $E$, put $r_E=(a,b,p,q)$,
$m=m_E$, $k=33a+22b+6p+5q$ and $\delta=66-mk\geqslant0$.
If $\delta=0$, then $11\mid m(p-q)$, with $mp\leqslant11$ and
$mq\leqslant13$. If $m(p-q)=11$, then $E=L_3$. If $m(p-q)=-11$,
then $3ma+2mb+mp=1$ gives the excluded vector $(0,0,1,12)$.
If $p=q>0$, primitivity gives $r_E=(0,0,1,1)$ and $m=6$, so $E$
is on $U$. If $p=q=0$, the only possible exceptional vector is
$(1,1,0,0)$, but $55$ does not divide $66$. Hence $\delta\geqslant1$.

We have $5mq<mk\leqslant65$, since $r_E$ has at least two positive
entries, so $mq\leqslant12$. Hence
\[
 \operatorname{coeff}_E(\Theta-B)
 =\frac{\delta}{66m}>\frac{q}{858}
 \geqslant\operatorname{coeff}_E g^*(\Theta_U-B_U).
\]
The last inequality is equality if $U=\PP^2$. For the blowup
$\lambda\colon\FF_1\to\PP^2$ we use $\lambda^*L_4=\widetilde L_4+E_{34}$,
with strict transform $\widetilde L_4$ and exceptional curve $E_{34}$.
By crepancy for $\Theta$, the exceptional divisor
$g^*(K_U+B_U)-(K_S+B)=(\Theta-B)-g^*(\Theta_U-B_U)$ is positive
along every contracted curve.

Each of Examples~\ref{plane}--\ref{weightedplane} gives one
isomorphism class of pairs. The dual points of an ordered
collection of four lines in general position form a projective frame.
This determines the pair in Example~\ref{plane} and the blowup in
Example~\ref{ruled} up to isomorphism. The pair in
Example~\ref{weightedplane} is given explicitly.

Fix a pair $(S_0,B_0)$ from these examples and a morphism
$g\colon S\to S_0$ as in the theorem. Write $a_0(E)=a(E,S_0,B_0)$
for a prime divisor $E$ over $S_0$. For a $g$-exceptional prime
divisor $E$, put $m_E=1/a(E,S,B)\in\ZZ_{>0}$. The inequality
$K_S+B\leqslant g^*(K_{S_0}+B_0)$ gives
\[
 0<a_0(E)\leqslant a(E,S,B)=1/m_E.
\]
Choose a log resolution
$\mu\colon W\to S_0$ of $(S_0,B_0)$ and let $D\subset W$ be the
reduced union of the strict transform of $\operatorname{Supp}B_0$
and the $\mu$-exceptional curves. If $E$ is not on $W$ and
$a_0(E)\leqslant1$, the blowup calculation in Lemma~\ref{rays} shows
that the successive centers of $E$ are crossings of the reduced
total transform of $D$.

For such an $E$, let $P\in D_1\cap D_2$ be its center on $W$, where
$D_1,D_2$ are components of $D$ with local equations $u_1,u_2$ at $P$. Then
$\ord_E$ is the monomial valuation in $u_1,u_2$ with weights
$r_i=\ord_E u_i$. Since $(S_0,B_0)$ is klt, the crossing formula gives
\[
 r_1a_0(D_1)+r_2a_0(D_2)=a_0(E)\leqslant 1,
 \qquad 1\leqslant r_i\leqslant\frac{1}{a_0(D_i)}\quad(i=1,2).
\]
The crossing $P$ and the bounded integral weights $(r_1,r_2)$
determine $\ord_E$. Together with the $\mu$-exceptional curves,
these give finitely many possible $g$-exceptional valuations.

Let $g_i\colon S_i\to S_0$ for $i=1,2$ extract the same exceptional
valuations. For each prime divisor $C_0\subset S_0$, let $C_i\subset S_i$
be its strict transform under $g_i$. The divisors $C_i$ exhaust the
$g_i$-nonexceptional prime divisors on $S_i$. Thus every prime divisor on
$S_1$ has divisorial center on $S_2$ and conversely. Applying
Lemma~\ref{divisorialcenters} in both directions gives
$S_1\simeq S_2$ over $S_0$.
The condition $g_*B=B_0$ fixes the coefficients of the nonexceptional
curves, while $m_E\leqslant1/a_0(E)$ gives finitely many possible
coefficients on each $g$-exceptional curve. This proves finiteness
of the isomorphism classes of $(S,B)$.
\end{proof}

\begin{theorem}\label{nef}
Let $(S,B)$ be a projective log canonical surface pair with standard
coefficients admitting an $\RR$-complement. Suppose that $A=-(K_S+B)$
is nef and $A\not\equiv0$. Then $\Compl(S,B)=66$ if and only if
$(S,B)$ is isomorphic to one of the pairs in Examples~\ref{plane}
and~\ref{ruled}.
\end{theorem}

\begin{proof}
Assume $\Compl(S,B)=66$ and take the morphism $g\colon S\to S_0$
constructed in the proof of Theorem~\ref{extremal}. Put
$A_0=-(K_{S_0}+g_*B)$. Since $A-g^*A_0$ is effective, exceptional
and nef over $S_0$, the negativity lemma gives $A=g^*A_0$.
The weighted plane case has $A_0\qq0$, contrary to $A\not\equiv0$.
If $(S_0,B_0)$ is as in Example~\ref{plane} or Example~\ref{ruled},
the strict inequality on every contracted curve forces $g$ to be an
isomorphism.
The converse follows from Examples~\ref{plane} and~\ref{ruled}.
\end{proof}

\begin{corollary}\label{curve}
Let $(S,B)$ be an exceptional projective surface pair with standard
coefficients. Suppose that $A$ is semiample and defines a contraction
$f\colon S\to C$ onto a smooth curve. Let $q$ be the least positive
integer such that $qA$ restricts to a principal divisor on the generic
fiber. Then $C\simeq\PP^1$, and there exist $\psi\in\CC(S)^*$ and
a $\QQ$-divisor $D$ on $C$ such that
\begin{equation}\label{descent}
 qA+\divi\psi=f^*D.
\end{equation}
For such a divisor $D$, we have $\Compl(S,B)=66$ if and only if
\[
 q=6,\qquad \deg D=\frac1{143},\qquad
 \{D\}=\frac6{11}p_1+\frac6{13}p_2
\]
for two distinct points $p_1,p_2\in C$.
\end{corollary}

\begin{proof}
By the definition of $q$, choose $\psi$ so that $R=qA+\divi\psi$ is
vertical. For $p\in C$, write $f^*p=\sum_i m_iF_i$ and let
$R_p=\sum_i b_iF_i$ be the part of $R$ over $p$. Since $A$ and
$f^*p$ have degree zero on the fiber components, we have
$R_p\cdot F_i=f^*p\cdot F_i=0$ for every $i$.
Put $d_p=\max_i b_i/m_i$. The divisor $N_p=d_pf^*p-R_p$ is effective
and omits at least one component of $f^*p$. If $N_p\ne0$, connectedness
of the fiber gives a component $F_i$ outside $\operatorname{Supp}N_p$
that meets $\operatorname{Supp}N_p$. Then $N_p\cdot F_i>0$, because
$S$ is a $\QQ$-factorial surface. This contradicts
$N_p\cdot F_i=0$, so $R_p=d_pf^*p$. Summing gives \eqref{descent}
with $D=\sum_p d_p\,p$. The ratio of two choices of $\psi$ restricts
to a unit on the proper, geometrically integral generic fiber, so
it is pulled back from $C$. Thus $D$ is determined up to linear
equivalence.

By the canonical bundle formula and \cite[Theorem~0.1]{Amb},
$-D/q\qq K_C+B_C+M_C$ with $B_C\geqslant0$ and $M_C$ nef.
Indeed, the pair is klt with effective boundary and the fibers are
connected, so the rank condition holds. Since $\deg D>0$, we get
$C\simeq\PP^1$.

If $\Compl(S,B)=66$, Theorem~\ref{nef} gives Example~\ref{ruled}.
The three sections have coefficients $1/2,2/3,5/6$, so $q=6$.
Since $A\qq F/858$, we have $\deg D=6/858$. The only nonintegral
coefficients of $6A$ occur along $F_3$ and $F_4$, with the
asserted fractional parts.

Conversely, an effective divisor of the form $nA+\divi u$ is
vertical. Hence $n=jq$ and $u/\psi^j$ is a rational function on
$C$. Thus by Lemma~\ref{exceptional}
\[
 \Compl(S,B)=q\min\{j>0\mid\deg\lfloor jD\rfloor\geqslant0\}.
\]
For $1\leqslant j<11$ the fractional part at $p_1$ is at least
$1/11>j/143$, so $\deg\lfloor jD\rfloor<0$. For $j=11$ we have
$\{11D\}=p_2/13$ and $\deg(11D)=1/13$, so
$\deg\lfloor11D\rfloor=0$. Hence $\Compl(S,B)=6\cdot11=66$.
\end{proof}

By Theorem~\ref{main} and Proposition~\ref{forced}, a projective
$\RR$-complementary surface pair with standard coefficients has
$n=\Compl(S,B)\leqslant54$ if any of $1/2,2/3,10/11$ is absent from
$B$. This applies in particular if all log discrepancies are
greater than $1/11$. An $n$-complement $\Theta$ gives $h_n>0$ via
the effective divisor $n\Theta-\lceil nB\rceil\sim D_n$.

Recall the following definition. 

\begin{definition}\label{stabilityinvariants}
Let $(S,B)$ be a klt log del Pezzo pair and put $A=-(K_S+B)$.
The \emph{alpha invariant} $\alpha(S,B)$ is the infimum of
$\operatorname{lct}(S,B;G)$ over effective $\QQ$-divisors $G\qq A$.
Here $\operatorname{lct}(S,B;G)$ is the largest $c\geqslant0$ for which
$(S,B+cG)$ is log canonical.

For a prime divisor $E$ over $S$, choose a smooth projective
birational model $\mu\colon Z\to S$ carrying $E$. The \emph{expected vanishing order}
$S_A(E)$ and the \emph{stability threshold} $\delta(S,B)$ are given by
\[
 S_A(E)=\frac{1}{A^2}\int_0^\infty \operatorname{vol}_Z(\mu^*A-tE)\,dt,
 \qquad \delta(S,B)=\inf_E\frac{a(E,S,B)}{S_A(E)},
\]
where the infimum runs over all prime divisors over $S$.
\end{definition}

\begin{proof}[Proof of Corollary~\ref{alphasection}]
Take a minimal $n$-complement $\Theta$. Since $G=\Theta-B\qq A$ is
nonzero, choose a component $P$ of $G$. Write
$\operatorname{coeff}_P B=1-1/m$. Then
$nm\operatorname{coeff}_P G$ is a positive integer. Hence
\[
 \alpha(S,B)\leqslant\operatorname{lct}(S,B;G)
 \leqslant\frac{1}{m\operatorname{coeff}_P G}\leqslant n.
\]
By \cite[Proposition~4.7]{BlL}, we have $\delta(S,B)\leqslant3\alpha(S,B)$.
Theorems~\ref{main} and~\ref{nef} give the bounds.

For $(S,B)=(\PP^2,B_{\PP^2})$ in Example~\ref{plane},
the pair $(\PP^2,13B/12)$ is log canonical, so
$a(E,\PP^2,B)\geqslant a(E,\PP^2,0)/13$ for every prime divisor $E$
over $\PP^2$. Since $\PP^2$ is K-semistable and $A\qq H/858$, the
valuative criterion \cite[Theorem~4.8]{BlL} and homogeneity of the
expected vanishing order give
\[
 a(E,\PP^2,B)\geqslant S_{-K_{\PP^2}}(E)/13=198S_A(E).
\]
By Definition~\ref{stabilityinvariants},
$198\leqslant\delta(\PP^2,B)\leqslant3\alpha(\PP^2,B)\leqslant198$.
\end{proof}

\begin{corollary}\label{allindices66}
Let $(S,B)$ be as in Theorem~\ref{extremal} with $\Compl(S,B)=66$.
Then $(S,B)$ has a unique $66$-complement. Let $g\colon S\to S_0$
be a morphism as in that theorem and put $B_0=g_*B$. The set of
complement indices of $(S,B)$, with zero adjoined, is
\[
 \begin{cases}
 \langle66,78,286,429\rangle &\text{if $(S_0,B_0)$ is as in Example~\ref{plane}},\\
 \langle66,78\rangle &\text{if $(S_0,B_0)$ is as in Example~\ref{ruled}},\\
 66\ZZ_{\geqslant0} &\text{if $(S_0,B_0)$ is as in Example~\ref{weightedplane}}.
 \end{cases}
\]
The brackets denote the additive monoid generated by the indicated
integers. In particular, the set of complement indices determines
$(S_0,B_0)$ up to isomorphism.
\end{corollary}

\begin{proof}
For each index, pushforward and crepant pullback in the proof of
Theorem~\ref{extremal} give inverse bijections between the complements
of $(S,B)$ and of $(S_0,B_0)$. The two pairs in
Examples~\ref{plane} and~\ref{ruled} are exceptional by
\cite[Proposition~5.3]{BL}, since both have minimal complement index
$66$. By Lemma~\ref{exceptional}, their complement indices are the
positive degrees with nonzero graded pieces in their rings
$R(\PP^2,B_{\PP^2})$ and $R(\FF_1,B_{\FF_1})$. The presentations in
Proposition~\ref{extremalrings} give the first two monoids, and the degree-$66$
piece of each ring has dimension one. Since a $66$-complement $\Theta$
is determined by the effective divisor
$66\Theta-\lceil66B_0\rceil\sim D_{66}$ on $S_0$, each of these pairs
has a unique $66$-complement.

For $(\PP(12,11,1),B_0)$ in Example~\ref{weightedplane}, any complement
$\Theta$ equals $B_0$, since $\Theta-B_0$ is effective and numerically
trivial. As $66(K_{S_0}+B_0)\sim0$ and the coefficient denominators
of $B_0$ are $2,3,11$, the boundary $B_0$ is an $n$-complement
exactly when $66$ divides $n$. The three monoids are distinct,
since $429$ occurs only for $(\PP^2,B_{\PP^2})$ and $78$ distinguishes
$(\FF_1,B_{\FF_1})$ from $(\PP(12,11,1),B_0)$.
\end{proof}

\begin{proposition}\label{extremalrings}
For the pairs in Examples~\ref{plane} and~\ref{ruled}, the graded rings
have the following presentations.
\begin{equation}\label{planering}
 R(\PP^2,B_{\PP^2})\simeq
 \frac{\CC[X_1,X_2,X_3,X_4]}{(X_1^2+X_2^3+X_3^{11}+X_4^{13})},
 \qquad \deg(X_1,\ldots,X_4)=(429,286,78,66).
\end{equation}
\begin{equation}\label{ruledring}
 R(\FF_1,B_{\FF_1})=\CC[z_{66},z_{78}],\qquad \deg z_{66}=66,\quad\deg z_{78}=78.
\end{equation}
Both pairs have minimal complement index $66$. Pushforward under
$\lambda$ embeds $R(\FF_1,B_{\FF_1})$ as a proper subring of the
sixth Veronese of $R(\PP^2,B_{\PP^2})$, with the original degrees.
\end{proposition}

\begin{proof}
For the plane pair put $A=-(K_{\PP^2}+B_{\PP^2})$,
$(m_1,m_2,m_3,m_4)=(2,3,11,13)$, $M=\prod_i m_i=858$ and $w_i=M/m_i$.
Then $D_M=MA\sim H$.
For $j\geqslant0$, let $c_i(j)$ be the least nonnegative residue of
$j$ modulo $m_i$ and put $\ell(j)=(j-\sum_i w_i c_i(j))/M$.
Since $w_i\equiv1\bmod m_i$ and $m_i\mid w_k$ for $k\ne i$,
$\ell(j)$ is an integer. Rounding gives
\[
 D_j=jA-\sum_i\frac{c_i(j)}{m_i}L_i
     =\sum_i c_i(j)D_{w_i}+\ell(j)D_M.
\]
In particular, $D_{w_i}=w_i A-L_i/m_i\sim0$. Choose nonzero sections
$x_i\in R_{w_i}(\PP^2,B_{\PP^2})$. The zero divisor of $x_i^{m_i}$
as a section of $\OOO_{\PP^2}(D_M)$ is $D_M-m_iD_{w_i}=L_i$.
Any three of the $x_i^{m_i}$ therefore form a basis in degree $M$.
Their unique linear relation has all coefficients nonzero.
Rescale the $x_i$ so that $\sum_i x_i^{m_i}=0$.

Sending $X_i$ to $x_i$ defines the map in \eqref{planering}.
In degrees divisible by $M$, the polynomial quotient is generated
by the $X_i^{m_i}$ with the single linear relation $\sum_i X_i^{m_i}=0$.
The map is an isomorphism in these degrees because $D_{kM}=kD_M$
and $D_M\sim H$. For general $j$, the congruences on the $w_i$
force the exponent of $X_i$ in any degree-$j$ monomial to be
$c_i(j)$ modulo $m_i$. Multiplication by $\prod_i X_i^{c_i(j)}$
thus identifies the degree-$M\ell(j)$ piece of the polynomial quotient
with its degree-$j$ piece, since the relation involves only the
$X_i^{m_i}$. Multiplication by $\prod_i x_i^{c_i(j)}$ gives the same
identification in $R(\PP^2,B_{\PP^2})$ by the formula for $D_j$, since
each $x_i$ trivializes $\OOO_{\PP^2}(D_{w_i})$.
If $\ell(j)<0$, both degree-$j$ pieces vanish.

On $\FF_1$ we have $T_1\sim T_2\sim E+F$,
$F_3\sim F_4\sim F$ and $K_{\FF_1}\sim-2E-3F$. With
$A=-(K_{\FF_1}+B_{\FF_1})$ and $M=858$, we have $D_M=MA\sim F$.
If $6\nmid j$, rounding increases at least one of the coefficients
of the three sections $E,T_1,T_2$ in $jB_{\FF_1}$. Since $A\cdot F=0$,
we have $D_j\cdot F<0$, so $R_j(\FF_1,B_{\FF_1})=0$.

For $6\mid j$, let $a$ and $b$ be the least nonnegative residues of
$j$ modulo $13$ and $11$, respectively. Then
\[
 D_j=jA-\frac{a}{13}F_4-\frac{b}{11}F_3
     =a D_{66}+b D_{78}+kD_M,\qquad
 k=\frac{j-66a-78b}{M}\in\ZZ .
\]
In particular, $D_{66}\sim D_{78}\sim0$. Choose nonzero sections
$z_{66}\in R_{66}(\FF_1,B_{\FF_1})$ and $z_{78}\in R_{78}(\FF_1,B_{\FF_1})$.
The sections $z_{66}^{13}$ and $z_{78}^{11}$ of $\OOO_{\FF_1}(D_M)$
have zero divisors $D_M-13D_{66}=F_4$ and $D_M-11D_{78}=F_3$,
respectively. They form a basis in degree $M$ because $F_3$ and $F_4$
are distinct fibers. For $k\geqslant0$, the products
$(z_{66}^{13})^s(z_{78}^{11})^{k-s}$ for $0\leqslant s\leqslant k$
form a basis in degree $kM$. Multiplication by $z_{66}^a z_{78}^b$
carries this basis to a basis in degree $j$ by the formula for $D_j$.
If $k<0$, there are no sections.
The exponents of any degree-$j$ monomial in $z_{66},z_{78}$ are
congruent to $a,b$ modulo $13,11$, respectively. This gives \eqref{ruledring}.

The first positive degree of each ring is $66$. A $j$-complement
$\Theta$ gives an effective divisor $j\Theta-\lceil jB\rceil\sim D_j$,
so neither pair has a complement of smaller index. The boundary
$B_{\PP^2}+L_4/M$ has coefficient $61/66$ on $L_4$ and is klt, since the
four lines have simple normal crossings. Its multiple by $66$ is
$\lceil66B_{\PP^2}\rceil$, and $D_{66}\sim0$ on $\PP^2$, so it is a
$66$-complement.

On $\FF_1$, put $\Theta_{66}=B_{\FF_1}+F_4/M$ and
$\Theta_{78}=B_{\FF_1}+F_3/M$. These have coefficients $61/66$ on $F_4$
and $71/78$ on $F_3$, respectively. Their common support
$E+T_1+T_2+F_3+F_4$ has simple normal crossings, so
$(\FF_1,\Theta_j)$ is klt for $j=66,78$. Since
$j\Theta_j=\lceil jB_{\FF_1}\rceil$ and $D_j\sim0$, the boundary
$\Theta_j$ is a $j$-complement of $(\FF_1,B_{\FF_1})$.
The coefficient on $E$ in the crepant pullback of the plane complement
is $10/11+61/66-1=5/6$, which gives $\Theta_{66}$.

With compatible canonical divisors, pushforward under $\lambda$
identifies $R(\FF_1,B_{\FF_1})$ with a subring of the sixth Veronese
of $R(\PP^2,B_{\PP^2})$, with the original degrees. Indeed, the
pushforward of $D_j$ on $\FF_1$ is $D_j$ for the plane pair, and
$R_j(\FF_1,B_{\FF_1})=0$ unless $6\mid j$. The inclusion is strict
because $\dim R_M(\FF_1,B_{\FF_1})=2$ and $\dim R_M(\PP^2,B_{\PP^2})=3$.
\end{proof}

\section{Threefold germs}\label{localsection}

In this section, we compare non-klt complements of threefold germs
with complements of the adjoint pair on a Koll\'ar component. We
prove Theorem~\ref{localbound} and study the plt blowup of the index
one cover when the least non-klt complement index exceeds $54$.

Prokhorov introduced plt blowups in \cite[Definition~2.1]{Pro00}.
For the definition with boundary, see \cite[Definition~3.5]{PS}.
We use the convention for klt germs of \cite[Definition~1.1]{LX}.

\begin{definition}\label{kollarcomponent}
Let $(X,B;x)$ be a klt germ. A \emph{plt blowup} of $(X,B;x)$ is a
projective birational morphism $f\colon Y\to X$ satisfying the
following conditions.
\begin{enumerate}
\item The morphism $f$ is an isomorphism over $X\setminus\{x\}$,
and the reduced fiber over $x$ is a prime divisor $E$.
\item The pair $(Y,E+B_Y)$ is purely log terminal (plt), where
$B_Y$ is the strict transform of $B$, and $-E$ is $\QQ$-Cartier
and $f$-ample.
\end{enumerate}
The divisor $E$ is called a \emph{Koll\'ar component} of $(X,B;x)$.
\end{definition}

Every klt germ admits a plt blowup by \cite[Section~2.3]{LX}.
Let $(X,B;x)$ be a three-dimensional klt germ with standard
coefficients and fix a plt blowup $f\colon Y\to X$ with Koll\'ar
component $E$. Write
\[
 K_Y+E+B_Y=f^*(K_X+B)+a(E,X,B)E,\qquad
 (K_Y+E+B_Y)|_E=K_E+\Delta.
\]
By adjunction \cite[Theorem~2.2.6 and Corollary~2.2.8]{Pro},
$(E,\Delta)$ is klt with standard coefficients.
Since $K_E+\Delta\qq a(E,X,B)E|_E$ and $a(E,X,B)>0$,
the divisor $-(K_E+\Delta)$ is ample.

\begin{proof}[Proof of Theorem~\ref{localbound}]
The klt log del Pezzo pair $(E,\Delta)$ admits a $\QQ$-complement by
Bertini. By \cite[Proposition~6.2]{PS}, every $n$-complement $\Delta^+$ on
$(E,\Delta)$ lifts to an $n$-complement on $(Y,E+B_Y)$ near $E$.
Indeed, $-(K_Y+E+B_Y)$ is $f$-ample, and the standard coefficients $b$
of $E+B_Y$ satisfy $\lfloor(n+1)b\rfloor\geqslant nb$. For the
coefficients $b<1$ of $\Delta$, we have
$\lfloor(n+1)b\rfloor=\lceil nb\rceil$, so the rounding condition on
the adjoint complement follows from $\Delta^+\geqslant\Delta$.
If $\Theta_Y$ is the lifted complement and
$n(K_Y+\Theta_Y)=\divi_Y\psi$, then
$n(K_X+f_*\Theta_Y)=\divi_X\psi$. Pulling back the latter equality
gives the former, so $f_*\Theta_Y$ is an $n$-complement with log
discrepancy zero along $E$.
By Theorem~\ref{main},
\[
 \Compl'(X,B;x)\leqslant\Compl(E,\Delta)\leqslant66.
\]
If $\Compl'(X,B;x)\leqslant6$, the assertion follows. Otherwise
$(E,\Delta)$ is exceptional by \cite[Proposition~5.3]{BL}, since
$\Compl(E,\Delta)>6$. In this case the indices of non-klt complements
of $(X,B;x)$ coincide with the indices of complements of $(E,\Delta)$
(cf.~\cite[Corollaries~3.17 and~3.18]{PS}). The lifting argument gives
one inclusion.

For the converse, let $\Theta=B+G$ be a $j$-complement that is non-klt
at $x$. Put $a=a(E,X,B)$ and $c=\operatorname{coeff}_E(f^*G)$. Since $(X,\Theta)$ is log
canonical, $0\leqslant c\leqslant a$. The strict transform
$G_Y=f^*G-cE$ is $\QQ$-Cartier and satisfies
\[
 G_Y|_E\qq-cE|_E\qq\frac{c}{a}\bigl(-(K_E+\Delta)\bigr).
\]
If $c<a$, add an effective $\QQ$-divisor in the ample class
$(1-c/a)(-(K_E+\Delta))$ to $G_Y|_E$. Lemma~\ref{exceptional}
then gives that $(E,\Delta+G_Y|_E)$ is klt, also when $c=a$.
The pair $(E,\Delta+(1+\eps)G_Y|_E)$ remains klt for sufficiently
small rational $\eps>0$. By inversion of adjunction
\cite[Corollary~2.2.7]{Pro}, $(Y,E+B_Y+(1+\eps)G_Y)$ is lc near $E$.
Taking the convex combination with $(Y,E+B_Y)$ shows that
$(Y,E+B_Y+G_Y)$ is plt near $E$.

We have
\[
 K_Y+E+B_Y+G_Y=f^*(K_X+\Theta)+(a-c)E.
\]
If $c<a$, the crepant pullback boundary would have coefficient
less than one along $E$ and $(X,\Theta)$ would be klt at $x$.
Thus $c=a$ and $E$ is the unique lc place of $(X,\Theta)$ over $x$.
For a rational $j$-canonical form $\eta$ with $\divi\eta=-j\Theta$,
adjunction for the residue gives
\[
 \divi\bigl(\operatorname{Res}_E(f^*\eta)\bigr)
   =-j(\Delta+G_Y|_E).
\]
Hence $\Delta+G_Y|_E$ is a $j$-complement of $(E,\Delta)$. In
particular, $\Compl'(X,B;x)=\Compl(E,\Delta)$, and
Theorem~\ref{main} gives the asserted restrictions.
\end{proof}

\begin{lemma}\label{localplane}
Let $(X,B;x)$ be a three-dimensional klt germ with standard
coefficients and $\Compl'(X,B;x)>54$. Then the adjoint pair
$(E,\Delta)$ of every plt blowup centered at $x$ is isomorphic
to $(\PP^2,B_{\PP^2})$ in Example~\ref{plane}.
\end{lemma}

\begin{proof}
The lifting argument in the proof of Theorem~\ref{localbound} gives
$\Compl(E,\Delta)\geqslant\Compl'(X,B;x)>54$ for any plt blowup
centered at $x$. Thus $\Compl(E,\Delta)=66$ by Theorem~\ref{main}.
By Theorem~\ref{nef}, $(E,\Delta)$ is isomorphic to one of the pairs in
Examples~\ref{plane} and~\ref{ruled}. Only the pair in Example~\ref{plane}
has ample log anticanonical divisor.
\end{proof}

Assume now that $(E,\Delta)\simeq(\PP^2,B_{\PP^2})$ and fix such
an isomorphism.
Write $D_i$ for the curve on $E$ corresponding to $L_i$ and set
\[
 (m_1,m_2,m_3,m_4)=(2,3,11,13),\quad M=\prod m_i=858,\quad
 w_i=M/m_i.
\]
Thus $\Delta=\sum(1-1/m_i)D_i$ and $w_i\equiv1\bmod m_i$.

\begin{lemma}\label{indexcover}
Let $(X,B;x)$ be a three-dimensional klt germ with standard
coefficients. Let $f\colon Y\to X$ be a plt blowup centered at $x$
with exceptional divisor $E$, and let $B_Y$ be the strict transform
of $B$. Define $\Delta$ by $(K_Y+E+B_Y)|_E=K_E+\Delta$ and assume
that $(E,\Delta)\simeq(\PP^2,B_{\PP^2})$ in Example~\ref{plane}.

Let $r$ be the Cartier index of $K_X+B$ at $x$ and let
$\pi\colon(V,o)\to(X,x)$ be the index one cover of $K_X+B$ over
the analytic germ at $x$, so $\deg\pi=r$. Let $W$ be the normalization
of the component of $Y\times_X V$ dominating $V$, with the fiber
product taken over the analytic germ at $x$. Write $p\colon W\to Y$
for the induced finite morphism.
Let $g\colon W\to V$ be the induced morphism. Then the following hold.
\begin{enumerate}
\item The morphism $g$ is a plt blowup centered at $o$ with exceptional
divisor $T$.
\item The restriction $p|_T$ identifies $T$ with $E$ and the different
of $(W,T)$ on $T$ with $\Delta$. The ramification index of $p$ along
$T$ is $r$.
\end{enumerate}
\end{lemma}

\begin{proof}
By Nakayama's lemma, an integral Weil divisor $D$ is Cartier at $x$
exactly when $\OOO_X(D)$ has a one-dimensional fiber at $x$. Its
analytic divisorial sheaf is the analytification of $\OOO_X(D)$ and
has the same fiber. Since each analytic branch also inherits the
coefficient of its algebraic prime divisor, the analytic Cartier index is $r$.

Choose a canonical divisor $K_X$ and an algebraic local equation
$\psi$ for $r(K_X+B)$. Let $K=\operatorname{Frac}\OOO_{X,x}^{\mathrm{an}}$.
The cover $\pi$ is the normalization of the analytic germ in $K(z)$
with $z^r=\psi$. Put $\ell=[K(z):K]$.
As in the proof of Lemma~\ref{cover}, we have $z^\ell\in K$ and
$\divi(z^\ell)=\ell(K_X+B)$, so $\ell=r$. Since $\OOO_{X,x}^{\mathrm{an}}$
is Henselian, there is a single point $o$ over $x$.

If a prime divisor $D$ has coefficient $1-1/m$ in $B$, the
ramification index over $D$ is $r/\gcd(r,\ord_D\psi)=m$.
Consequently $B_\pi=B$. The ramification formula gives
$K_V=\pi^*(K_X+B)=\divi z$ for compatible canonical divisors.
Thus $K_V$ is linearly trivial. The same formula shows that $V$
is klt, hence canonical since $K_V$ is Cartier.

The cover $\pi$ is the analytification of the algebraic index one
cover defined by $\psi$. Applying
\cite[Lemma~2.13]{LX} to the algebraic cover shows that
$g\colon W\to V$ is a plt blowup with prime exceptional divisor
$T=(p^{-1}(E))_{\mathrm{red}}$. The ramification formula gives
\[
 K_W+T=p^*(K_Y+E+B_Y).
\]

The induced map $p_T\colon T\to E$ is a cyclic quotient,
since the covering group acts transitively on a general fiber
and preserves $T$. By adjunction
$K_T+\Delta_T=p_T^*(K_E+\Delta)$, where $\Delta_T$ has standard
coefficients. The ramification index over $D_i$ therefore divides
$m_i$, and there is no other branch curve. If $\deg p_T>1$,
let $\rho\colon E'\to E$ be an intermediate cyclic cover of
prime degree. Since the $m_i$ are pairwise coprime, $\rho$ has
at most one branch curve. Let $L\subset E$ be that line, or any
line if $\rho$ has no branch curve, and put $U=E\setminus L\simeq\mathbb A^2$.
By purity of the branch locus, $\rho^{-1}(U)\to U$ is finite
\'etale of prime degree. The source $\rho^{-1}(U)$ is connected
since $E'$ is irreducible. This contradicts simple connectedness
of $\mathbb A^2$ over $\CC$.
Hence $p_T$ is an isomorphism and $\Delta_T=\Delta$. As $T$ is
the only divisor over $E$, the ramification index is $r$.
\end{proof}

We identify $T$ with $E$ and use the same notation for the four
lines. In particular, $-(K_T+\Delta)\qq H/M$ for a line $H$.

\begin{lemma}\label{charts}
Let $W$ and $T$ be as in Lemma~\ref{indexcover}. Then $W$ has
cyclic quotient singularities near $T$.
At a point $p\in T$ the local Cartier index of $T$ is
$\prod_{p\in D_i}m_i$. On the local index one cover for $T$ there
are smooth coordinates $z,s_1,s_2$ with $T^\sharp=\{z=0\}$.
On $T^\sharp$ the cover takes the $m_i$th root of each line $D_i$
through $p$. The deck group of the local index one cover acts on
$z$ by a faithful character.
\end{lemma}

\begin{proof}
Let $l$ be the local Cartier index of $T$. Let
$\rho\colon W^\sharp\to W$ be the normalization near $p$ in the
extension defined by $z^l=\psi$, where $\divi\psi=lT$ locally.
By minimality of $l$, the cover $\rho$ is connected of degree $l$.
It is cyclic and \'etale in codimension one.
The reduced pullback $T^\sharp$ is Cartier with equation $z=0$.
The pair $(W^\sharp,T^\sharp)$ is plt by the ramification formula for log
discrepancies. Thus $T^\sharp$ is normal and its components are
disjoint. Each component dominates $T$ and contains the unique point
over $p$ of the connected analytic cover. Hence $T^\sharp$ is
irreducible. The map $\rho$ is generically unramified along $T^\sharp$,
so its deck group acts faithfully on $T^\sharp$. At codimension one
points of $T^\sharp$, the variety $W^\sharp$ is smooth because $T^\sharp$
is Cartier and regular there. Thus the different on $T^\sharp$ is zero.

Write $\rho_T\colon T^\sharp\to T$ for the restriction of $\rho$.
By adjunction $K_{T^\sharp}=\rho_T^*(K_T+\Delta)$.
Thus $\rho_T$ has ramification index $m_i$ over each line $D_i$
through $p$ and has no other branch divisor near $p$.
Choose a small polydisk $U$ around $p$ in $T$ in coordinates where
the lines $D_i$ through $p$ are coordinate axes, and put
$U^\circ=U\setminus\bigcup_{p\in D_i}D_i$. By purity,
$\rho_T^{-1}(U^\circ)\to U^\circ$ is finite \'etale.
Fix $b\in U^\circ$. For each $D_i$ through $p$, let
$\gamma_i\in\pi_1(U^\circ,b)$ be the class of the loop that turns
once around zero in the coordinate defining $D_i$ and keeps the
other coordinate fixed. The classes $\gamma_i$ form a basis of
the free abelian group $\pi_1(U^\circ,b)$.
Let $g_i\in\boldsymbol\mu_l$ be the monodromy of $\gamma_i$ in
the cover $\rho_T^{-1}(U^\circ)\to U^\circ$. Each $g_i$ has order $m_i$
by ramification, and the $g_i$ generate $\boldsymbol\mu_l$ by
connectedness. Since the $m_i$ are pairwise coprime, multiplication
identifies $\prod_{p\in D_i}\langle g_i\rangle$ with $\boldsymbol\mu_l$.
Hence $l=\prod_{p\in D_i}m_i$.
By uniqueness of normalization, $\rho_T$ is the product of the
$m_i$th root maps along these lines. Thus $T^\sharp$ is smooth,
and $W^\sharp$ is smooth because $T^\sharp$ is Cartier.
Lift the two eigenparameters on $T^\sharp$ by averaging
to obtain $s_1,s_2$. Together with $z$ they give smooth coordinates,
and the character on $z$ is faithful by construction.
\end{proof}

\section{Index one cover}\label{sectionring}

In this section, we prove factoriality of the analytic index one cover.
Using the valuation of $T$ from Lemma~\ref{indexcover}, we obtain its
equation and deck group action in Theorem~\ref{localclassification}.

Since $K_V$ is Cartier, $a(T,V,0)$ is a positive integer. Put
$k=-\deg\OOO_T(MT)$, which is a positive integer by
Lemma~\ref{charts} and relative ampleness. Restricting
$K_W+T=g^*K_V+a(T,V,0)T$ to $T$ gives
$
 1=a(T,V,0)k.
$
Thus $a(T,V,0)=k=1$ and $K_W=g^*K_V\sim0$.

\begin{lemma}\label{factorial}
Let $(V,o)$ be the source of the index one cover in
Lemma~\ref{indexcover}. Then the analytic germ $(V,o)$ is factorial.
\end{lemma}

\begin{proof}
Let $D$ be a Weil divisor near $T$. For $p\in T$, let
$\rho\colon(W^\sharp,p^\sharp)\to(W,p)$ be the local cover in
Lemma~\ref{charts}, with deck group $G_p$. The fractional ideal
$I_D=\OOO_{W^\sharp}(-\rho^*D)_{p^\sharp}$ is principal since
$W^\sharp$ is smooth. Let $\chi_{D,p}$ be the character of $G_p$
on the one-dimensional fiber of $I_D$ at $p^\sharp$. Projecting a
generator to the $\chi_{D,p}$-eigenspace gives a function $f_{D,p}$
with nonzero image in the fiber. Thus $f_{D,p}$ generates $I_D$ and
$\divi f_{D,p}=\rho^*D$.

Multiplication of fractional ideals makes $[D]\mapsto\chi_{D,p}$ a
homomorphism from the analytic local class group $\Cl(W,p)$ to the
character group of $G_p$, since the pullback of an equation of a
principal divisor is an invariant generator. If $\chi_{D,p}=1$, then
$f_{D,p}=\rho^*f$ for a
meromorphic function $f$ on $(W,p)$, and
\[
 \rho^*\divi f=\divi f_{D,p}=\rho^*D.
\]
Pullback of divisors is injective, so $D=\divi f$. Hence the
homomorphism is injective. The equation $z$ of $\rho^*T$ has a
faithful character by Lemma~\ref{charts}, so $[T]$ generates
$\Cl(W,p)$. Since the order of $G_p$ divides $M$ at every point
$p\in T$, the divisor $MD$ is Cartier near $T$. Put
$d(D)=\deg(\OOO_W(MD)|_T)$.

By adding $d(D)T$ we may assume that $d(D)=0$. On
$D_i^\circ=D_i\setminus\bigcup_{k\ne i}D_k$, the local class of $T$
has order $m_i$. The residue $b_i\bmod m_i$ for which $D-b_iT$ is
Cartier at a point of $D_i^\circ$ is locally constant, since
Cartierness holds on a neighborhood of that point. The curve
$D_i^\circ$ is connected, so one choice of $b_i$ works along
$D_i^\circ$. Then $(M/m_i)(D-b_iT)$ is
Cartier along $T$ outside a finite set, since the other indices
divide $M/m_i$. On a general line in $T$, the degree of the
resulting line bundle is $(d(D)+b_i)/m_i$, since $d(T)=-1$.
This degree is an integer and $d(D)=0$, so $m_i\mid b_i$.
At a crossing $p\in D_i\cap D_j$, the stabilizers of nearby points
of $T^\sharp$ over $D_i^\circ$ and $D_j^\circ$ generate $G_p$ by
Lemma~\ref{charts}. At each such point, $f_{D,p}$ divided by the
pullback of a local equation of $D$ is a unit with character
$\chi_{D,p}$. Its value at the point is fixed by the stabilizer and
is nonzero, so $\chi_{D,p}$ is trivial on that stabilizer. Hence
$\chi_{D,p}=1$ at each crossing. It follows that $D$ is Cartier
near $T$ and $\OOO_T(D)\simeq\OOO_T$ since $T\simeq\PP^2$ and
$d(D)=0$.

Set $\mathcal I_j=\OOO_W(-jT)$ and
$\mathcal F_j=\mathcal I_j/\mathcal I_{j+1}$ for $j\geqslant0$.
These quotients are line bundles on $T$. In fact, on the charts of
Lemma~\ref{charts} they are the invariants in $z^j\CC\{s_1,s_2\}$.
Invariance prescribes one residue class for the exponent of each
ramified parameter, giving a free module of rank one over the
invariant ring on $T^\sharp$. In particular $H^1(T,\mathcal F_j)=0$.

By relative Serre vanishing for $-MT$, applied to the finitely many
residue classes modulo $M$, we have
$R^1g_*(\OOO_W(D)\otimes\mathcal I_j)=0$ for $j\gg0$.
Descending induction using the quotients $\mathcal F_j$ gives the
same vanishing for all $j\geqslant0$. Thus the constant section on
$T$ lifts to a section of $\OOO_W(D)$ trivializing it near $T$.
Applying this to the strict transform of a Weil divisor on $V$
and pushing forward proves the assertion.
\end{proof}

\begin{proposition}\label{gr}
Let $\pi\colon(V,o)\to(X,x)$ and $T$ be as in Lemma~\ref{indexcover}.
Then the valuation $\ord_T$ gives a graded isomorphism
\[
 \operatorname{gr}_T\OOO_{V,o}\simeq R(\PP^2,B_{\PP^2}),
\]
where $R(\PP^2,B_{\PP^2})$ has the presentation \eqref{planering}.
A generator of the deck group of $\pi$ acts on the piece of degree
$j$ by $\zeta^j$ for a primitive $r$th root of unity $\zeta$.
\end{proposition}

\begin{proof}
The exact sequence
$0\to\mathcal I_{j+1}\to\mathcal I_j\to\mathcal F_j\to0$
and the vanishing $R^1g_*\mathcal I_{j+1}=0$ from
Lemma~\ref{factorial} identify the degree $j$ piece with
$H^0(T,\mathcal F_j)$.
Using a trivialization of $K_W$, adjunction gives compatible
isomorphisms
\begin{equation}\label{filtrationsheaf}
 \mathcal F_j\simeq
 \OOO_T(-jK_T-\lceil j\Delta\rceil).
\end{equation}
Indeed, upstairs on the charts of Lemma~\ref{charts} the restriction
of $-j(K_{W^\sharp}+T^\sharp)$ is $-jK_{T^\sharp}$.
Taking invariants is exact. Under $s\mapsto s^{m_i}$ a rational
section of $-jK_T$ pulls back to a regular section upstairs if
its order downstairs is at least $\lceil j(1-1/m_i)\rceil$.
This proves \eqref{filtrationsheaf} in codimension one. Both sides
are line bundles on the normal surface $T$, so the isomorphism
extends over $T$. Under \eqref{filtrationsheaf}, the product
$\mathcal F_j\otimes\mathcal F_k\to\mathcal F_{j+k}$ is multiplication
of rational tensors followed by the inclusion given by
$\lceil j\Delta\rceil+\lceil k\Delta\rceil\geqslant\lceil(j+k)\Delta\rceil$.
Since $(T,\Delta)\simeq(\PP^2,B_{\PP^2})$ by Lemma~\ref{indexcover},
\eqref{filtrationsheaf} therefore identifies the associated graded
ring with $R(\PP^2,B_{\PP^2})$. By Lemma~\ref{indexcover}, the deck
group fixes $T$ pointwise and acts faithfully on its conormal line at
the generic point. Choose the generator acting on that line by
$\zeta$. It acts by $\zeta^j$ on $\mathcal F_j$ and hence on the
piece of degree $j$.
\end{proof}

\begin{corollary}\label{analytic}
Let $\pi\colon(V,o)\to(X,x)$ be the index one cover in
Lemma~\ref{indexcover}. Then $(V,o)$ is analytically isomorphic to
the hypersurface germ in Theorem~\ref{localclassification}, with the
diagonal $\boldsymbol\mu_r$-action of that theorem.
\end{corollary}

\begin{proof}
Let $R=\OOO_{V,o}^{\mathrm{an}}$ with maximal ideal $\mathfrak m_o$ and
put $\mathfrak a_j=(g_*\mathcal I_j)_o=\{f\in R\mid\ord_T f\geqslant j\}$
for $j\geqslant0$.
Let $x_i\in\operatorname{gr}_T R$ be the images of the generators
$X_i$ of degrees $w_i$ from \eqref{planering} under the identification
in Proposition~\ref{gr}. Identify the deck group
with $\boldsymbol\mu_r$ so that $\xi$ acts on degree $j$ by $\xi^j$.
For each $i$, use averaging to project a lift of $x_i$ in
$\mathfrak a_{w_i}$ to the character $\xi\mapsto\xi^{w_i}$.
This gives an analytic eigenfunction $u_i$ with initial form $x_i$. Put
$(u,v,w,t)=(u_1,u_2,u_3,u_4)$.

Since $\mathcal I_{a+kM}=\mathcal I_a\otimes\OOO_W(-kMT)$ for
$0\leqslant a<M$, relative ampleness of $-MT$ gives finite
generation of $\bigoplus_{j\geqslant0}\mathfrak a_j$ over $R$.
Let $b$ bound the degrees of its homogeneous generators. As
$T$ is centered at $o$, we have $\mathfrak a_1=\mathfrak m_o$.
A monomial of degree $j$ in the generators has at least
$\lceil j/b\rceil$ positive-degree factors, all in $\mathfrak m_o$.
Thus
\[
 \mathfrak m_o^j\subseteq\mathfrak a_j
 \subseteq\mathfrak m_o^{\lceil j/b\rceil}.
\]
The filtrations $(\mathfrak a_j)$ and $(\mathfrak m_o^j)$ therefore
define the same completion $\widehat R$.

Give $U_i$ weight $w_i$, and write $\operatorname{in}_{\mathbf w}$
for the initial form or initial ideal with respect to
$\mathbf w=(w_1,w_2,w_3,w_4)$. Define
\[
 \Phi\colon\CC[[U_1,U_2,U_3,U_4]]\longrightarrow\widehat R,
 \qquad U_i\longmapsto u_i.
\]
By successively lifting initial forms, every element in the closure
of $\mathfrak a_j$ in $\widehat R$ has a preimage under $\Phi$ of
weight at least $j$. Thus $\Phi$ is surjective and
$\operatorname{in}_{\mathbf w}(\ker\Phi)$ is the kernel of the induced
graded map $\CC[U_1,\ldots,U_4]\to\operatorname{gr}_T R$,
$U_i\mapsto x_i$. By Proposition~\ref{gr} and \eqref{planering},
\[
 \operatorname{in}_{\mathbf w}(\ker\Phi)=(F_0),
 \qquad F_0=U_1^2+U_2^3+U_3^{11}+U_4^{13}.
\]
By Nakayama's lemma the $u_i$ generate $\mathfrak m_o$ and give
an analytic embedding in $\CC^4$ with coordinates $U_i$.
Let $F\in\CC\{U_1,U_2,U_3,U_4\}$ generate its height-one defining
ideal. Then $\ker\Phi=(F)$.
Weighted initial forms multiply, so
$\operatorname{in}_{\mathbf w}((F))=(\operatorname{in}_{\mathbf w}(F))$.
After rescaling $F$, we have $\operatorname{in}_{\mathbf w}(F)=F_0$.
Since the embedding is equivariant,
the projection of $F$ to the character $\xi\mapsto\xi^M$ belongs
to $(F)$. The projection preserves the initial form $F_0$ of weight
$M$, so the quotient of the projected equation by $F$ has nonzero
constant term.
\end{proof}

\section{Indices and boundary}\label{indices}

In this section, we construct a non-klt $66$-complement on the
quotients in Theorem~\ref{localclassification} and determine their
induced boundaries and possible complement indices.

\begin{proof}[Proof of Theorem~\ref{localclassification}]
Suppose first that $\Compl'(X,B;x)>54$. Lemma~\ref{localplane} gives
$(E,\Delta)\simeq(\PP^2,B_{\PP^2})$ for the adjoint pair of a
Koll\'ar component $E$. Lemma~\ref{indexcover} gives
the index one cover $\pi$ with $B=B_\pi$, and Corollary~\ref{analytic}
gives its equation and the diagonal action. 
Suppose now that $(X,B;x)$ is the quotient in the statement.

\textbf{Step 1.} We construct a plt blowup of the quotient and compute
the Cartier index of $K_X+B$. Write $F$ for the equation of $V$ and $\omega$ for the residue of
$du\wedge dv\wedge dw\wedge dt/F$. Put
$(x_1,x_2,x_3,x_4)=(u,v,w,t)$ and let $g\colon W\to V$ be the
weighted blowup with weight $w_i$ on $x_i$. Its exceptional divisor is
\[
 T=\{u^2+v^3+w^{11}+t^{13}=0\}\subset\PP(429,286,78,66).
\]
Let $G_W$ be the strict transform of $t=0$ with coefficient $1/66$.
On the covering chart $x_i=z^{w_i}$ and $x_j=z^{w_j}y_j$ for $j\ne i$, the
strict transform has equation
\[
 F_i=z^{-M}F=1+\sum_{j\ne i}y_j^{m_j}+zh_i=0,
\]
where $h_i$ is holomorphic since every monomial of $h$ has weight
greater than $M$. On $F_i=z=0$ some $y_j$ is nonzero and hence
$\partial F_i/\partial y_j\ne0$, so the strict transform and its
exceptional divisor are smooth there. On $F_i=z=y_4=0$ with $i\ne4$,
the same argument gives $j\ne4$ with nonzero partial derivative.
Thus $y_4=0$, the strict transform of $t=0$, meets the exceptional
divisor transversely. For $i=4$ the strict transform of $t=0$ is empty.

The chart group $\boldsymbol\mu_{w_i}$ acts on $z,y_j$ with weights
$1,-w_j$. It acts freely off $z=0$ and at a general point of $z=0$,
since $\gcd(w_1,w_2,w_3,w_4)=1$. Thus the chart maps are \'etale in
codimension one and $(W,T+G_W)$ is plt near $T$. Since the covering
charts are smooth near $z=0$ and $g$ is proper and an isomorphism
away from the origin, $V$ is smooth away from the origin and normal.
The substitutions give $\ord_T x_j=w_j$. The chart Jacobian has
order $\sum w_i-1$ and $F=z^MF_i$, so
$\ord_T\omega=\sum w_i-1-M=0$. Thus $g$ is crepant with
$a(T,V,0)=1$, and $V$ is klt and Gorenstein, hence canonical.

By the computation of the $M$th Veronese in Proposition~\ref{extremalrings},
$T\simeq\PP^2$ and the curves $D_i=\{x_i=0\}$ on $T$ are four lines
in general position. The stabilizer
at a general point of $x_i=0$ on $T$ has order
$\gcd(w_j\mid j\ne i)=m_i$. Adjunction gives the different
$\Delta$ of Example~\ref{plane}.

The diagonal action of $\boldsymbol\mu_r$ lifts on the covering charts
by $z\mapsto\xi z$
with the $y_j$ fixed, since the monomials of $h$ have weight
$M$ modulo $r$. It fixes $T$ pointwise and acts faithfully on
its generic normal line. Write
$p\colon W\to Y=W/\boldsymbol\mu_r$ and let $E$ be the image of $T$.
Then $T\to E$ is an isomorphism and $p^*E=rT$. For the strict
transform $B_Y$ of $B$, the ramification formula gives
$K_W+T=p^*(K_Y+E+B_Y)$. Hence $(Y,E+B_Y)$ is plt and its different
on $E$ is $\Delta$. Since $-T$ is ample over $V$, the divisor
$-E$ is ample over $X$. Thus $Y\to X$ is a plt blowup of $x$.

The deck group $\boldsymbol\mu_r$ acts on $\omega$ by the character of weight
$\sum w_i-M=1$. The equality $K_V=\pi^*(K_X+B)$ shows that the
quotient pair is klt. The tensor $\omega^{\otimes r}$ descends to
a rational $r$-canonical form with divisor $-rB$. A smaller positive
power cannot be made invariant by multiplying by a unit, since the
origin is fixed. This proves that the index is $r$.
The quotient map $\pi$ is the index one cover. Indeed, let $\eta$
be a rational top form on $X$ with divisor $K_X$. Then
$\gamma=\pi^*\eta/\omega$ has a faithful character and
$\divi\gamma=\pi^*(K_X+B)$ by the ramification formula. Thus
$\gamma^r=\pi^*\psi$ for a local equation $\psi$ of $r(K_X+B)$,
and $\gamma$ generates the covering extension.

\textbf{Step 2.} We determine the least complement indices and identify
the valuation of the weighted exceptional divisor on the algebraic model.
Suppose that $\Theta$ is an $n$-complement at $x$. Pull back the
corresponding rational $n$-canonical form with divisor $-n\Theta$.
The pullback is $\omega^{\otimes n}/P$, where $P$ is a regular
eigenfunction of weight $n$ modulo $r$, with
$\divi P=n\pi^*(\Theta-B)$. Put $s=\ord_T P$. Log canonicity gives
$s\leqslant n$. Every nonunit has order at least $66$, since the
four coordinates generate the maximal ideal and have orders $w_i$.
If $n<66$, then $P$ is a unit and $\Theta=B$, so the complement is
klt.

The tensor $\omega^{\otimes66}/t$ is invariant and descends to a
rational $66$-canonical form with divisor $-66\Theta_{66}$, where
$\pi^*(\Theta_{66}-B)=\divi(t)/66$. In particular,
$\Theta_{66}\geqslant B$. Since $g$ is crepant and $\ord_T t=66$,
we have
\[
 K_W+T+G_W=g^*(K_V+\divi(t)/66).
\]
The chart calculation gives $(W,T+G_W)$ plt near $T$, so
$(V,\divi(t)/66)$ is log canonical with log discrepancy zero
along $T$. By the ramification formula, $\Theta_{66}$ is a non-klt
$66$-complement on the analytic quotient.

We obtain $\Compl'(X,B;x)=66$ for the analytic germ. For an algebraic
germ, Theorem~\ref{localbound} gives the same upper bound, and the
lower bound follows from the analytic case. Since $B$ is an
$n$-complement if and only if $r\mid n$, we have
$\Compl(X,B;x)=\min\{r,66\}$.

For an algebraic germ, choose a plt blowup with exceptional divisor
$E_{\mathrm{alg}}$ and a non-klt $66$-complement of $(X,B;x)$.
For this complement the eigenfunction $P$ is a nonunit, so the bounds
$66\leqslant\ord_T P\leqslant66$ give $\ord_T P=66$. Hence the image
$E$ of the weighted exceptional divisor $T$ is an lc place of the
analytic complement. By the proof of Theorem~\ref{localbound},
$E_{\mathrm{alg}}$ is the unique lc place of the algebraic complement
over $x$. The same argument applies on the analytic plt blowup,
whose adjoint pair is $(\PP^2,B_{\PP^2})$ by Lemma~\ref{localplane}.
Thus $E$ and $E_{\mathrm{alg}}$ define the same valuation. The
extension of this valuation to the index one cover is unique by
Lemma~\ref{indexcover}, so $\ord_T$ is also the valuation of the
exceptional divisor on the normalized pullback of the algebraic
plt blowup. For algebraic $X$, we use $E$, $W$, and $T$ in the rest
of the section for the models over this plt blowup.

\textbf{Step 3.} We compute the ramification boundary, the local divisor
class group, and the minimal log discrepancy. 
For $i\ne j$, let $\{k,\ell\}=\{1,2,3,4\}\setminus\{i,j\}$.
The restriction of $F$ to the coordinate plane $\{x_i=x_j=0\}$
has weighted initial form $x_k^{m_k}+x_\ell^{m_\ell}$, so
$V\cap\{x_i=x_j=0\}$ has codimension two in $V$. At a point with
exactly one zero coordinate $x_i$, the stabilizer has order
$\gcd(r,m_i)$. When all coordinates are nonzero, the stabilizer
is trivial. Thus the least common denominator of $B$ is
$q=\gcd(r,M)$.

Let $D$ be a Weil divisor on the analytic germ $(X,x)$. By
Lemma~\ref{factorial}, the fractional ideal $I_D=\OOO_V(-\pi^*D)_o$
is a free rank-one module over $\OOO_{V,o}^{\mathrm{an}}$.
Write $\chi_D$ for the
character of $\boldsymbol\mu_r$ on $I_D/\mathfrak m_oI_D$, where
$\mathfrak m_o$ is the maximal ideal. The equality
$I_DI_{D'}=I_{D+D'}$ gives $\chi_{D+D'}=\chi_D\chi_{D'}$. If $D$ is
principal, the pullback of its equation is an invariant generator of
$I_D$. Thus $[D]\mapsto\chi_D$ is
a homomorphism to the character group of $\boldsymbol\mu_r$.
Projecting a generator of $I_D$ to the $\chi_D$-eigenspace gives
a generator $f_D$ by Nakayama's lemma. If $\chi_D=1$, then
$f_D=\pi^*f$ for a meromorphic function $f$ on $(X,x)$, and
$\pi^*\divi f=\divi f_D=\pi^*D$ gives $\divi f=D$. Hence the
homomorphism is injective.

For a prime divisor $A$ on $V$, let $J_A\subseteq\boldsymbol\mu_r$
be its inertia group and let $s_A$ be a local equation of $D$ at
the generic point of $\pi(A)$. Since $\divi f_D=\pi^*D$, the quotient
$b_A=f_D/\pi^*s_A$ is a unit at the generic point of $A$. For
$\xi\in J_A$, we have $\xi^*b_A=\chi_D(\xi)b_A$. The group $J_A$
acts trivially on the residue field at $A$, so reduction gives
$\overline b_A=\chi_D(\xi)\overline b_A$. Since $\overline b_A\ne0$,
we have $\chi_D|_{J_A}=1$. By the stabilizer calculation, the groups
$J_A$ generate the subgroup of $\boldsymbol\mu_r$ of order $q$.
It follows that the analytic local class group has order at most $r/q$.
The algebraic local class group injects into the analytic one by the
Cartier criterion in the proof of Lemma~\ref{indexcover}. In both
class groups, $q(K_X+B)$ has order $r/q$ by the definition of $r$.

Since the ramification index along $T$ is $r$, we have
$a(E,X,B)=a(T,V,0)/r=1/r$. All log discrepancies belong to
$\frac1r\ZZ_{>0}$, so $E$ computes $\operatorname{mld}_x(X,B)$.
\end{proof}

\begin{corollary}\label{localgap}
Let $(X,B;x)$ be a three-dimensional klt germ with standard
coefficients. If $X$ is not $\QQ$-factorial at $x$, then
$\Compl'(X,B;x)\leqslant54$. The same bound holds if $B=0$ and
$(X,x)$ is canonical but not factorial.
\end{corollary}

\begin{proof}
If $\Compl'(X,B;x)>54$, the proof of
Theorem~\ref{localclassification} gives equality with $66$ and
a finite class group. In the canonical case with $B=0$ we have
$1/r\geqslant1$, whence $r=1$.
\end{proof}

\begin{proposition}\label{semigroup}
Let $(X,B;x)$ be a three-dimensional klt germ with standard
coefficients and $\Compl'(X,B;x)=66$. Let $r$ be the Cartier index
of $K_X+B$ at $x$, and let $\Lambda$ be the additive submonoid of
$\ZZ_{\geqslant0}$ generated by $66,78,286,429$. Then for each
positive integer $n$, the germ admits an $n$-complement that is
non-klt at $x$ if and only if $n\in\Lambda$. It admits an
$n$-complement if and only if $n\in\Lambda+r\ZZ_{\geqslant0}$.
\end{proposition}

\begin{proof}
By the proof of Theorem~\ref{localbound}, the indices of non-klt
complements of $(X,B;x)$ are the indices of complements of $(E,\Delta)$.
By Lemma~\ref{exceptional} and Proposition~\ref{gr}, these are the
positive degrees with nonzero graded pieces in $R(\PP^2,B_{\PP^2})$.
They are precisely the positive elements of $\Lambda$ by
\eqref{planering}.

For an arbitrary $n$-complement, take $P$ as in the proof of
Theorem~\ref{localclassification}. Put $s=\ord_T P$. Then
$s\in\Lambda$ and $s\leqslant n$. The form $\omega$ generates $K_W$
at the generic point of $T$ by crepancy. Since the deck group
fixes $T$ pointwise, its character on the conormal line of $T$ is
the character $\xi\mapsto\xi$ of $\omega$. The initial form of $P$
therefore has character $\xi\mapsto\xi^s$, while $P$ has character
$\xi\mapsto\xi^n$. Thus $s\equiv n\bmod r$ and
$n\in\Lambda+r\ZZ_{\geqslant0}$.

The boundary $B$ is an $n$-complement for every positive multiple
$n$ of $r$. For $s>0$ in $\Lambda$ and $k\geqslant0$, choose an
$s$-complement $\Theta_s$ of $(X,B;x)$ that is non-klt at $x$. Then
$(s\Theta_s+krB)/(s+kr)$ is an $(s+kr)$-complement, as follows
from convexity of log canonicity and linear equivalence.
\end{proof}

\begin{example}\label{index61}
For $h=0$ and $r=61$ we have $B=0$. The least index
of a complement is $61$, whereas the least index of a non-klt
complement is $66$. For $r=67$ both indices are $66$ by
Theorem~\ref{localclassification}.
\end{example}

\begin{corollary}\label{volume}
Let $(X,B;x)$ and $r$ be as in Proposition~\ref{semigroup}.
Then the normalized volume is
\[
 \widehat{\operatorname{vol}}(x,X,B)
 =\frac{\operatorname{mld}_x(X,B)}{858^2}=\frac1{858^2r}.
\]
\end{corollary}

\begin{proof}
By Corollary~\ref{alphasection} the Koll\'ar component
$(E,\Delta)$ has stability threshold $198$ and is K-semistable
by \cite[Theorem~4.8]{BlL}. By \cite[Theorem~1.2 and Lemma~2.11]{LX}
the valuation $\ord_E$ minimizes the normalized volume, with value
$a(E,X,B)(K_E+\Delta)^2$. Here $a(E,X,B)=1/r$ by
Theorem~\ref{localclassification} and $(K_E+\Delta)^2=1/858^2$
by Example~\ref{plane}.
\end{proof}

\section{Fano type threefolds}\label{globalsection}

In this section, we prove Theorem~\ref{global}, using residues to
lift surface complements when the Mori fiber space has a
positive-dimensional base.

\begin{lemma}\label{mori}
Let $g\colon Y\to T$ be a Mori fiber space with $Y$ a
$\QQ$-factorial threefold of Fano type. Let $S$ be a prime divisor
such that $(Y,S)$ is plt and $-(K_Y+S)$ is semiample on $Y$ and
$\QQ$-linearly trivial over $T$. Then $(Y,S)$ admits an
$n$-complement for some $n\leqslant66$.
\end{lemma}

\begin{proof}
The divisor $S$ is $g$-ample and horizontal. Write $h=g|_S$ and
$K_S+\Delta=(K_Y+S)|_S$. The surface pair $(S,\Delta)$ is klt with
standard coefficients and $-(K_S+\Delta)$ is semiample. Hence it
admits a $\QQ$-complement. If $T$ is a point, $\rho(Y)=1$ and the
assertion follows from \cite[Proposition~6.8]{BL}.

Suppose $\dim T>0$. If $\eta$ is a rational $n$-canonical form on
$Y$ such that $\divi\eta+nS$ is vertical, then
\begin{gather}
 \divi\eta+nS=g^*D,\label{residue-pullback}\\
 \divi(\operatorname{Res}_S\eta)+n\Delta
   =(\divi\eta+nS)|_S=h^*D\label{residue-adjunction}
\end{gather}
for a $\QQ$-Cartier $\QQ$-divisor $D$ on $T$.
Since $\divi\eta+nS\sim n(K_Y+S)$ and $K_Y+S$ is $\QQ$-linearly
trivial over $T$, there exist a positive integer $m$, a Cartier divisor
$D_0$ on $T$ and $\psi\in\CC(Y)^\times$ such that
\[
 m(\divi\eta+nS)=g^*D_0+\divi\psi.
\]
The divisor $\divi\psi$ is vertical over $T$, so $\psi$ restricts
to a unit on the proper, geometrically integral generic fiber of $g$.
Hence $\psi=g^*\psi_0$ for some $\psi_0\in\CC(T)^\times$. This proves
\eqref{residue-pullback} with $D=(D_0+\divi\psi_0)/m$.

For \eqref{residue-adjunction}, restricting \eqref{residue-pullback}
to $S$ gives $(\divi\eta+nS)|_S=h^*D$. At a general point of a prime
divisor on $S$, take the local cyclic cover
$p\colon(\widetilde Y,\widetilde S)\to(Y,S)$ from a smooth pair,
\'etale in codimension one. Adjunction on $(\widetilde Y,\widetilde S)$
gives
\[
 \divi\bigl(\operatorname{Res}_{\widetilde S}(p^*\eta)\bigr)
   =(\divi(p^*\eta)+n\widetilde S)|_{\widetilde S}.
\]
For $p_S=p|_{\widetilde S}$, the residue on $\widetilde S$ is
$p_S^*(\operatorname{Res}_S\eta)$ and the ramification divisor of
$p_S$ is $p_S^*\Delta$. The displayed identity is therefore the
pullback by $p_S$ of
$\divi(\operatorname{Res}_S\eta)+n\Delta=(\divi\eta+nS)|_S$.

For $G\geqslant0$ a $\QQ$-Cartier divisor on $T$, we have
\begin{equation}\label{lclift}
 (S,\Delta+h^*G)\ \text{lc}\quad\Longrightarrow\quad
 (Y,S+g^*G)\ \text{lc}.
\end{equation}
Otherwise, at the log canonical threshold $c<1$ there is an lc
center of $(Y,S+cg^*G)$ mapping to a proper subset of $T$.
By \cite[Lemma~3.15]{BL} there is an lc center on $S$ for the
adjoint pair mapping into the same subset. This is impossible,
since $(S,\Delta+ch^*G)$ is klt by convexity. To construct the
complement, it suffices to find $\eta$ as in \eqref{residue-pullback} with
$n\leqslant66$, $D\leqslant0$ and $(S,\Delta-h^*D/n)$ lc.
Indeed, $(Y,S-g^*D/n)$ is then lc by \eqref{lclift} and
$n(K_Y+S-g^*D/n)\sim0$ by \eqref{residue-pullback}.

Suppose $\dim T=1$. Put $K=\CC(T)$ and let $(F,C)=(Y_K,S_K)$
be the generic fiber of $(Y,S)$ over $T$. Write $(\overline F,\overline C)$
for its base change to an algebraic closure $\overline K$ of $K$.
The surface $\overline F$ is normal and connected since $Y$ is
normal and $g$ is a contraction. The curve $\overline C$ is smooth
by generic smoothness of $h$ and connected
because it supports an effective ample Cartier divisor on $\overline F$.
Thus $h$ has connected fibers by Stein factorization.
Take an $n$-complement $\Delta^+$ of $(S,\Delta)$ with $n\leqslant66$
by Theorem~\ref{main}. The effective divisor $\Delta^+-\Delta$ has
degree zero on $C$ since $K_S+\Delta$ is $\QQ$-linearly trivial over $T$.
It follows that $\Delta^+-\Delta$ is vertical over $T$ and
$n(K_C+\Delta|_C)\sim0$.

Put $L=n(K_F+C)$ and let $L_{\overline K}$ denote its pullback to
$\overline F$. The pair $(\overline F,\overline C)$ is plt, and its
adjoint divisor on $\overline C$ is the pullback of $K_C+\Delta|_C$.
Thus $L_{\overline K}$ is Cartier near $\overline C$ by
\cite[Lemma~3.18(2)]{BL}, and $L_{\overline K}|_{\overline C}\sim0$.
Since $K_F+C\qq0$, the class of $L_{\overline K}$ in $\Cl(\overline F)$
has finite order $m$. Take the cyclic cover $p$ of $\overline F$
defined by a trivialization of $mL_{\overline K}$. The cover $p$ is
connected by minimality of $m$, and $p^{-1}(\overline C)$ is the
disjoint union of $m$ copies of $\overline C$ since
$L_{\overline K}|_{\overline C}\sim0$ and $\overline K$ is algebraically
closed. On the other hand, $p^{-1}(\overline C)$ supports the pullback
of an effective ample Cartier multiple of $\overline C$, so it is
connected. Thus $m=1$ and $L_{\overline K}\sim0$.

Since $L_{\overline K}$ is Cartier, so is $L$ by faithfully flat descent.
By base change to $\overline K$, the space $H^0(F,\OOO_F(L))$ is
one-dimensional, and a nonzero section pulls back to a nowhere vanishing
section of $\OOO_{\overline F}(L_{\overline K})$. This section therefore
trivializes $\OOO_F(L)$. Choose a rational $n$-canonical form $\eta_F$
on $F$ with $\divi\eta_F=-nC$. Tensoring $\eta_F$ with the pullback of
the $n$th tensor power of a nonzero rational differential on $T$ gives
a rational $n$-canonical form $\eta$ on $Y$ with $\divi\eta+nS$ vertical.
Let $\eta_S^+$ be a rational $n$-canonical form on $S$ with
$\divi\eta_S^+=-n\Delta^+$. By \eqref{residue-adjunction}, the ratio
$\eta_S^+/\operatorname{Res}_S\eta$ has vertical divisor. Since $h$ has
connected fibers, this ratio is $h^*a$ for some $a\in K^\times$.
Replacing $\eta$ by $(g^*a)\eta$ gives
$h^*D=-n(\Delta^+-\Delta)$. Since $h$ is surjective, $D\leqslant0$,
and the adjoint pair is $(S,\Delta^+)$.

Suppose now that $\dim T=2$. The geometric generic fiber is a
projective line meeting $S$ in two points. Write
$S\xrightarrow{\lambda}U\xrightarrow{\tau}T$ for the Stein
factorization of $h$. Then $\lambda$ is birational and $\tau$ has
degree two. Put $\Delta_U=\lambda_*\Delta$. Since $K_S+\Delta$
is $\QQ$-linearly trivial over $T$, we have
$K_S+\Delta=\lambda^*(K_U+\Delta_U)$.
Indeed, a multiple of $K_S+\Delta$ is linearly equivalent to a
pullback from $T$, and the equality follows by pushing forward and
pulling back.

Let $K=\CC(T)$, let $F=Y_K$ be the generic fiber of $g$, and put
$K'=\CC(U)$. The divisor $S|_F$ splits into two rational points over $K'$.
Choose a coordinate $z$ on $F_{K'}\simeq\PP^1_{K'}$ in which they
are $0$ and $\infty$. Write $\alpha=dz/z$ for the rational
differential on $F_{K'}$ over $K'$. A change of coordinate preserving
the unordered pair $\{0,\infty\}$ has the form $z\mapsto az$ or
$z\mapsto a/z$ with $a\in (K')^\times$, so it preserves $\alpha$ or
changes its sign. Since the Galois group of $K'/K$ preserves the
unordered pair, $\alpha^{\otimes n}$ is defined on $F$ over $K$
for even $n$.

Let $\beta$ be a rational $n$-canonical form on $T$. Via
$\omega_Y\simeq\Omega^1_{Y/T}\otimes g^*\omega_T$ over the smooth
locus of $g$ above $T_{\mathrm{reg}}$, the product
$\eta=\alpha^{\otimes n}\otimes g^*\beta$ is a rational
$n$-canonical form on $Y$. The differential $\alpha$ has divisor
$-\{0\}-\{\infty\}$ on $F_{K'}$, so $\divi\eta+nS$ is vertical.
The residues of $\alpha$ at $0$ and $\infty$ are $1$ and $-1$.
Since $n$ is even, their $n$th powers are both one and
$\operatorname{Res}_S\eta=h^*\beta$.

Applying this construction for $n=2$ and pushing
\eqref{residue-adjunction} to $U$ shows that
$\divi(\tau^*\beta)+2\Delta_U=\tau^*D$.
In particular $\Delta_U$ is invariant under the involution of $\tau$.
For a prime divisor $P$ on $T$, choose a prime divisor $Q$ on $U$
above $P$. Let $e$ be the ramification index of $\tau$ along $Q$ and
write $\operatorname{coeff}_Q\Delta_U=1-1/m$ with $m\in\ZZ_{>0}$.
Both $e$ and $m$ depend only on $P$. Define $\Delta_T$ by
\[
 \operatorname{coeff}_P\Delta_T
 =\frac{e-1+\operatorname{coeff}_Q\Delta_U}{e}
 =1-\frac1{em}.
\]
Thus $\Delta_T$ has standard coefficients, and the ramification
formula gives $K_U+\Delta_U=\tau^*(K_T+\Delta_T)$. The pair
$(U,\Delta_U)$ is klt by crepancy of $\lambda$, so the finite
morphism criterion gives that $(T,\Delta_T)$ is klt. Here $T$ is
$\QQ$-factorial, being a surface of Fano type. The divisor
$-(K_T+\Delta_T)$ is semiample since its pullback
by $h$ is semiample. This follows by descent under $\lambda$ and
taking norms under $\tau$.

By Theorem~\ref{main}, $(T,\Delta_T)$ admits an \emph{even}
$n$-complement $\Delta_T^+$ with $n\leqslant66$. If the minimal
index $j$ is odd, a $j$-complement is also a $2j$-complement,
and $\varphi(2j)=\varphi(j)$ and $2j\ne60$ give $2j\leqslant66$.
Take $\beta$ with divisor $-n\Delta_T^+$ and form $\eta$ with
residue $h^*\beta$. Pushing
\eqref{residue-adjunction} to $U$ and applying the ramification formula gives
\[
 \tau^*D=\divi(\tau^*\beta)+n\Delta_U
        =-n\tau^*(\Delta_T^+-\Delta_T).
\]
Thus $D=-n(\Delta_T^+-\Delta_T)\leqslant0$. The pair
$(S,\Delta-h^*D/n)$ is lc since it is the crepant pullback of
$(T,\Delta_T^+)$ under $h$. The boundary $S-g^*D/n$ is the
desired $n$-complement.
\end{proof}

\begin{proof}[Proof of Theorem~\ref{global}]
We use the reduction of \cite[proof of Theorem~6.13]{BL}.
Take a non-klt $\QQ$-complement $\Gamma$ on $X$ and a
$\QQ$-factorial dlt modification
$f\colon(Y_0,\Gamma_0)\to(X,\Gamma)$. Since every $f$-exceptional
divisor is an lc place of $(X,\Gamma)$, $Y_0$ is of Fano type by
\cite[Lemma~2.13]{FFMP}.

Choose a component $S_0$ of $\lfloor\Gamma_0\rfloor$. Run a
$-(K_{Y_0}+S_0)$-minimal model program. Since $Y_0$ is of Fano type and
$-(K_{Y_0}+S_0)\qq\Gamma_0-S_0\geqslant0$, it ends on a
$\QQ$-factorial model $Y$ of Fano type on which $-(K_Y+S)$ is
semiample, where $S$ is the transform of $S_0$. By
\cite[Lemma~2.12]{BL}, $S_0$ survives the program. The transform
$\Gamma_Y$ of $\Gamma_0$ is a crepant $\QQ$-complement, since the
principal equation for a multiple of $K_{Y_0}+\Gamma_0$ is preserved
under pushforward.

Let $\Theta$ be an $n$-complement of $(Y,S)$ on the semiample model
$Y$. Choose $K_X$, $K_{Y_0}$ and $K_Y$ as the divisors of the same
rational top form. Write $n(K_Y+\Theta)=\divi_Y\psi$ and define $\Theta_0$ by
$n(K_{Y_0}+\Theta_0)=\divi_{Y_0}\psi$.

Let $Y^-\dashrightarrow Y^+$ be a divisorial contraction or flip in
the $-(K_{Y_0}+S_0)$-minimal model program, and write $S^-$ and $S^+$
for the transforms of $S_0$. Define $\Theta^\pm$ by
$n(K_{Y^\pm}+\Theta^\pm)=\divi_{Y^\pm}\psi$. On a common resolution
with projections $p_\pm\colon W\to Y^\pm$, the negativity lemma
for the $-(K_{Y^-}+S^-)$-negative step gives
\[
 p_-^*(K_{Y^-}+S^-)\leqslant p_+^*(K_{Y^+}+S^+).
\]
Both $K_{Y^-}+\Theta^-$ and $K_{Y^+}+\Theta^+$ pull back to
$\frac1n\divi_W\psi$, so
\[
 p_-^*(\Theta^--S^-)=p_+^*(\Theta^+-S^+)
   +\bigl(p_+^*(K_{Y^+}+S^+)-p_-^*(K_{Y^-}+S^-)\bigr).
\]
If $\Theta^+\geqslant S^+$, both terms on the right are effective.
Pushing forward by $p_-$ gives $\Theta^-\geqslant S^-$. Starting from
$\Theta\geqslant S$ on $Y$ and applying this implication in reverse
order gives $\Theta_0\geqslant S_0$. The pair $(Y_0,\Theta_0)$ is lc
by crepancy. Pushing forward the principal divisor gives
\[
 n(K_X+f_*\Theta_0)=\divi_X\psi,\qquad
 f^*(K_X+f_*\Theta_0)=K_{Y_0}+\Theta_0.
\]
Thus $f_*\Theta_0$ is an $n$-complement of the zero boundary on $X$
with lc place $S_0$.

Suppose $(Y,S)$ is not plt and take a $\QQ$-factorial dlt modification
$p\colon(Y',D)\to(Y,S)$. A small projective birational morphism
onto the $\QQ$-factorial variety $Y$ is an isomorphism. If $p$ were
an isomorphism, $(Y,S)$ would be dlt with irreducible reduced
boundary and hence plt. Thus $p$ extracts a divisor. Since $Y$ is
klt, all $p$-exceptional divisors are centered in $S$. The boundary
$D$ is reduced, and since $S$ is $\QQ$-Cartier,
$\operatorname{Supp}D=p^{-1}(S)$. This inverse image is connected
because $S$ and the fibers of $p$ are connected. The strict
transform of $S$ and the exceptional divisors give at least two
components, so two components meet and $(Y',D)$ is not plt.
Every $p$-exceptional divisor is also an lc place of $(Y,\Gamma_Y)$
because $S\leqslant\Gamma_Y$. Thus $Y'$ is of Fano type by
\cite[Lemma~2.13]{FFMP}. The divisor $-(K_{Y'}+D)$ is semiample as
the pullback of $-(K_Y+S)$. Apply \cite[Theorem~6.11]{BL} with
$B=D$, $B'=0$, and the contraction defined by $-(K_{Y'}+D)$.
The resulting monotonic $n$-complement, with
$n\in\{1,2,3,4,6\}$, pushes forward to an $n$-complement of $(Y,S)$.

If $(Y,S)$ is plt and $-(K_Y+S)$ is big, the adjoint surface pair
has standard coefficients and semiample log anticanonical divisor.
It admits an $n$-complement with $n\leqslant66$ by
Theorem~\ref{main}. Lift this complement by
\cite[Proposition~6.2]{PS}.

It remains to consider the plt case when $-(K_Y+S)$ defines a
contraction $Y\to Z$ with $\dim Z<3$. The divisor $S$ is horizontal,
since its restriction to a general fiber is anticanonical up to
$\QQ$-linear equivalence and the fiber is of Fano type.
Run a $K_Y$-minimal model program over $Z$ to a Mori fiber space
$g_1\colon Y_1\to T_1$ over $Z$, and let $S_1$ be the transform of
$S$. Each step is crepant for $K_Y+S$ and preserves $S$, since it
is a $(-S)$-negative step over $Z$. Thus $(Y_1,S_1)$ is plt and
$-(K_{Y_1}+S_1)$ is pulled back from $Z$. Lemma~\ref{mori} gives an
$n$-complement of $(Y_1,S_1)$ with $n\leqslant66$. Its crepant
transform on $Y$ is an $n$-complement of $(Y,S)$.
Sharpness follows from Example~\ref{globalexample}.
\end{proof}

\begin{example}\label{globalexample}
Let $r>66$ be relatively prime to $858$. Consider
\[
 X_r=\{u^2+v^3+w^{11}+t^{13}=0\}
 \subset\PP(429,286,78,66,r),
\]
with weighted homogeneous coordinates $u,v,w,t,s$ in that order.
The variety $X_r$ is a $\QQ$-factorial klt Fano threefold of Picard
number one with $\Compl(X_r,0)=66$. If $D_s$ and $D_t$ are the
coordinate divisors, then $D_s+D_t/66$ is a non-klt $66$-complement
of $(X_r,0)$.

Put $x_r=[0:0:0:0:1]\in X_r$. The chart $s\ne 0$ identifies the germ
$(X_r,x_r)$ with the quotient in Theorem~\ref{localclassification}
with $h=0$. Away from $x_r$, the hypersurface has quotient singularities.
The hypersurface is well-formed, since the four weights obtained by
omitting any one weight have greatest common divisor one and every
coordinate stratum of codimension two meets the hypersurface properly. Thus
$-K_{X_r}\sim(r+1)H$ for the class $H$ of $\OOO_{X_r}(1)$.
The variety is $\QQ$-factorial by Theorem~\ref{localclassification}
and the quotient charts.

On $U=X_r\cap\{uvwt\ne0\}$, put $a=vwt/u$,
$x=u^2/t^{13}$, and $y=v^3/t^{13}$. The function $a$ has weight
one. Reducing the degree of a Laurent monomial in $u,v,w,t$ modulo
$2,3,11,13$ shows that the monomials of degree zero are generated
by $x,y,w^{11}/t^{13}$ and their inverses. Since
$w^{11}/t^{13}=-1-x-y$ and adjoining $s$ adds the invariant
coordinate $s/a^r$, we obtain
\[
  \Gamma(U,\OOO_U)
  =\CC[x^{\pm1},y^{\pm1},(1+x+y)^{-1},s/a^r].
\]
Thus $U$ is factorial. Each of the four coordinate divisors outside
$U$ is irreducible, since the corresponding sum of three powers has
an isolated singularity. By localization they generate $\Cl(X_r)$
and each is $\QQ$-linearly equivalent to a multiple of $H$.
Hence $\rho(X_r)=1$.

Since $66D_s+D_t\sim-66K_{X_r}$, it suffices to check log canonicity of
$(X_r,D_s+D_t/66)$. Away from $x_r$, the coordinate divisors
meet transversely on the smooth covering charts. We have $x_r\notin D_s$,
and the pullback of $D_t$ to the index one cover of $(X_r,x_r)$ is
$\divi(t)$. Log canonicity at $x_r$ follows from the construction of the
$66$-complement in the proof of Theorem~\ref{localclassification}.
The local lower bound
$\Compl(X_r;x_r)=66$ excludes all smaller indices.
\end{example}


\begin{thebibliography}{FFMP25}

\bibitem[Amb04]{Amb}
F.~Ambro, \emph{Shokurov's boundary property},
J. Differential Geom. \textbf{67} (2004), 229--255.
Theorem numbering follows \arx{math/0210271v1}.

\bibitem[BF24]{BF}
E.~Bayer-Fluckiger, \emph{K3 surfaces, cyclotomic polynomials and
orthogonal groups}, Eur. J. Math. \textbf{10} (2024), article~36.
\doi{10.1007/s40879-024-00745-1}.

\bibitem[Bir19]{Bir}
C.~Birkar, \emph{Anti-pluricanonical systems on Fano varieties},
Ann. of Math. (2) \textbf{190} (2019), 345--463.
\doi{10.4007/annals.2019.190.2.1}.

\bibitem[BL26]{BL}
C.~Birkar and J.~Liu, \emph{On explicit bounds of Fano threefolds},
J. Reine Angew. Math. \textbf{835} (2026), 171--218.
\doi{10.1515/crelle-2025-0056}.

\bibitem[BlL22]{BlL}
H.~Blum and Y.~Liu, \emph{Openness of uniform K-stability in families
of $\QQ$-Fano varieties}, Ann. Sci. \'Ec. Norm. Sup\'er. (4)
\textbf{55} (2022), 1--41. Numbering follows \arx{1808.09070v2}.

\bibitem[CHX24]{CHX}
G.~Chen, J.~Han and Q.~Xue, \emph{Boundedness of complements for
log Calabi--Yau threefolds}, Peking Math. J. \textbf{7} (2024), 1--33.
\doi{10.1007/s42543-022-00057-x}.

\bibitem[CMLP07]{CMLP}
C.~Ciliberto, M.~Mendes Lopes and R.~Pardini,
\emph{Surfaces with $K^2<3\chi$ and finite fundamental group},
Math. Res. Lett. \textbf{14} (2007), no.~6, 1069--1086. \arx{0706.1784v1}.

\bibitem[ETW26]{ETW}
L.~Esser, B.~Totaro and C.~Wang,
\emph{Calabi--Yau varieties of large index},
Algebr. Geom. \textbf{13} (2026), 639--666.
\doi{10.14231/AG-2026-019}.
Proposition numbering follows \arx{2209.04597v2}.

\bibitem[FFMP25]{FFMP}
F.~Figueroa, S.~Filipazzi, J.~Moraga and J.~Peng, \emph{Complements
and coregularity of Fano varieties}, Forum Math. Sigma \textbf{13}
(2025), e39. \doi{10.1017/fms.2024.69}.

\bibitem[Fuj12]{Fuj12}
O.~Fujino, \emph{Minimal model theory for log surfaces},
Publ. Res. Inst. Math. Sci. \textbf{48} (2012), 339--371.

\bibitem[HLL25]{HLL}
J.~Han, J.~Liu and Y.~Luo, \emph{ACC for minimal log discrepancies
of terminal threefolds}, Adv. Math. \textbf{480} (2025),
part~A, 110457. \doi{10.1016/j.aim.2025.110457}.
Numbering follows \arx{2202.05287v2}.

\bibitem[HLS26]{HLS}
J.~Han, J.~Liu and V.~V.~Shokurov, \emph{ACC for minimal log
discrepancies of exceptional singularities}, Peking Math. J.
\textbf{9} (2026), 225--257. \doi{10.1007/s42543-024-00091-x}.
Numbering follows \arx{1903.04338v2}.

\bibitem[HS26]{HS}
Y.~He and V.~V.~Shokurov, \emph{On the gap of thresholds},
\arx{2610.30020v1}, 2026.

\bibitem[Ish00]{Ish}
S.~Ishii, \emph{The global indices of log Calabi--Yau varieties},
\arx{math/0003060}, 2000.

\bibitem[IP01]{IP}
S.~Ishii and Yu.~Prokhorov, \emph{Hypersurface exceptional singularities},
Internat. J. Math. \textbf{12} (2001), 661--687.
Page references are to \arx{math/9910123v3}.

\bibitem[Keu15]{Keum}
J.~Keum, \emph{K3 surfaces with an automorphism of order $66$,
the maximum possible}, J. Algebra \textbf{426} (2015), 273--287.
\doi{10.1016/j.jalgebra.2014.12.018}.
Theorem numbering follows \arx{1402.6803v2}.

\bibitem[Kol97]{Kol}
J.~Koll\'ar, \emph{Singularities of pairs}, in
\emph{Algebraic geometry (Santa Cruz, 1995)}, Proc. Sympos. Pure Math.
\textbf{62}, Part~1, Amer. Math. Soc., Providence, RI, 1997, 221--287.
Numbering follows \arx{alg-geom/9601026v2}.

\bibitem[Kud03]{K}
S.~A.~Kudryavtsev, \emph{Classification of exceptional log del Pezzo
surfaces with $\delta=1$}, Izv. Math. \textbf{67} (2003), 461--497.
\doi{10.1070/IM2003v067n03ABEH000435}.

\bibitem[LX20]{LX}
C.~Li and C.~Xu, \emph{Stability of valuations and Koll\'ar components},
J. Eur. Math. Soc. \textbf{22} (2020), 2573--2627.
Numbering follows \arx{1604.05398v5}.

\bibitem[Mas25]{Mas}
Y.~Masamura, \emph{Relations between indices of Calabi--Yau varieties
and pairs}, Int. Math. Res. Not. IMRN (2025), no.~10, rnaf114.
\doi{10.1093/imrn/rnaf114}.

\bibitem[MO98]{MO}
N.~Machida and K.~Oguiso,
\emph{On K3 surfaces admitting finite non-symplectic group actions},
J. Math. Sci. Univ. Tokyo \textbf{5} (1998), 273--297.

\bibitem[Mor24]{Mor}
J.~Moraga, \emph{Coregularity of Fano varieties}, Geom. Dedicata
\textbf{218} (2024), Paper No.~40.

\bibitem[Pro00]{Pro00}
Yu.~G.~Prokhorov, \emph{Blow-ups of canonical singularities}, in
Algebra (Moscow, 1998), de Gruyter, Berlin, 2000, 301--317.
Numbering follows \arx{math/9810097v5}.

\bibitem[Pro01]{Pro}
Yu.~G.~Prokhorov, \emph{Lectures on complements on log surfaces},
MSJ Memoirs \textbf{10}, Mathematical Society of Japan, Tokyo, 2001.
Numbering follows \arx{math/9912111v2}.

\bibitem[PS01]{PS}
Yu.~G.~Prokhorov and V.~V.~Shokurov,
\emph{The first main theorem on complements: from global to local},
Izv. Math. \textbf{65} (2001), 1169--1196.
Numbering follows \arx{math/9912200v2}.

\bibitem[SS10]{SS}
M.~Sch\"utt and T.~Shioda, \emph{Elliptic surfaces}, in
\emph{Algebraic Geometry in East Asia---Seoul 2008}, Adv. Stud. Pure Math.
\textbf{60}, Mathematical Society of Japan, Tokyo, 2010, 51--160.
Theorem numbering follows \arx{0907.0298v3}.

\bibitem[Sho93]{ShoFlips}
V.~V.~Shokurov,
\href{https://doi.org/10.1070/IM1993v040n01ABEH001862}{\emph{Three-fold log flips}},
Russian Acad. Sci. Izv. Math. \textbf{40} (1993), 95--202.

\bibitem[Sho00]{Sho}
V.~V.~Shokurov, \emph{Complements on surfaces},
J. Math. Sci. (New York) \textbf{102} (2000), 3876--3932.
Numbering follows \arx{alg-geom/9711024v4}.

%\bibitem[Sho20]{Sho20}
%V.~V.~Shokurov, \emph{Existence and boundedness of $n$-complements},
%\arx{2012.06495v1}, 2020.

\bibitem[Zen23]{Zeng}
X.~Zeng, \emph{Boundedness of $n$-complements on surfaces},
\arx{2305.19252v1}, 2023.
\end{thebibliography}
\end{document}